\documentclass[letterpaper,journal]{IEEEtran}
\usepackage[T1]{fontenc}
\usepackage{amsmath,amssymb,amsthm,mathtools}
\usepackage{booktabs,tabularx,array}
\usepackage{algorithm,algpseudocode}
\usepackage{placeins}
\usepackage{microtype}
\usepackage{stfloats}
\usepackage{needspace}
\usepackage{cite}
\usepackage{xcolor}
\usepackage[hidelinks,hypertexnames=false]{hyperref}
\hypersetup{pdftitle={Closed-Loop Decision-Focused Learning for Model Predictive Control of Hybrid Energy Storage in AI Data Centers},pdfauthor={Qichao Cao, Lidong Guo, Zongnan Jiang,  Changqing Wang, and Bo Zeng}}

\newcommand{\R}{\mathbb{R}}
\newcommand{\hist}{\mathbf{h}}
\DeclareMathOperator*{\argmin}{arg\,min}
\newtheorem{proposition}{Proposition}
\newtheorem{definition}{Definition}

\newtheorem{theorem}{Theorem}
\newtheorem{remark}{Remark}
\newcolumntype{Y}{>{\raggedright\arraybackslash}X}
\newcommand{\meanSD}[3]{\ensuremath{#1\,\pm\,\makebox[#3][r]{\ensuremath{#2}}}}
\title{Closed-Loop Decision-Focused Learning for Model Predictive Control of Hybrid Energy Storage in AI Data Centers}
\author{Qichao Cao, Lidong Guo, Zongnan Jiang,  Changqing Wang, and Bo Zeng%
	\thanks{\textit{(Corresponding author: Changqing Wang.)}}%
	\thanks{Qichao Cao is with the Department of Mathematics, Southern University of Science and Technology, Shenzhen 518055, Guangdong, China (e-mail: caoqc2024@mail.sustech.edu.cn).}%
	\thanks{Lidong Guo and Zongnan Jiang are both with the Wind and Solar (Clean Power) R\&D Department, Petrochina Shenzhen New Energy Research Institute Co., Ltd., Shenzhen 518109, Guangdong, China (e-mail: paulguo@petrochina.com.cn; jzn01@petrochina.com.cn).}%
	\thanks{Changqing Wang is with Shenzhen Bus Group Co., Ltd., Shenzhen 518036, Guangdong, China (e-mail: 18612481010@163.com).}%
	\thanks{Bo Zeng is with the Department of Industrial Engineering and the Department of Electrical and Computer Engineering, University of Pittsburgh, Pittsburgh, PA 15261 USA (e-mail: bzeng@pitt.edu).}%
	}

\begin{document}
	\bstctlcite{dflympc:bstcontrol}
	\maketitle
	
	\begin{abstract}
		Artificial intelligence data centers are expanding rapidly,
		and their load fluctuations can stress grid infrastructure.
		A hybrid energy storage system (HESS) can help smooth grid import by using load predictions to schedule charging and discharging through model predictive control (MPC). However, load predictors are often trained
		independently of control, and lower prediction error does not
		necessarily reduce operating cost. To combine the two processes,
		we propose closed-loop decision-focused learning (DFL) for
		MPC of HESS. A predictor is trained to minimize realized
		operating costs, accounting for how predictions affect executed control actions and, through state evolution, subsequent dispatch decisions.
		We replace the mixed-integer dispatch problem with a convex
		quadratic program (CQP) obtained by relaxing charge--discharge
		constraints and adding an auxiliary energy upper bound.
		Under sufficient cost-weight conditions, the CQP has a unique
		optimal point which satisfies charge--discharge complementarity.
		We derive a conservative mapping of this dispatch policy for
		backward propagation through the closed loop and a computable
		bound on the CQP's optimal-value gap to the original formulation.
		Simulations using held-out GPU power traces from MIT Supercloud
		show that DFL achieves a significant reduction in the mean realized dispatch
		cost relative to a predictor trained with mean squared error.
	\end{abstract}
	
	
	\section{Introduction}
	\label{sec:introduction}
	\IEEEPARstart{R}{apid}
	advances in artificial intelligence (AI) and machine learning are driving the expansion of the data center industry. By the end of 2028, data centers are predicted to account for up to 12\% of total U.S. electricity consumption~\cite{shehabi20242024}.
	During large-scale AI model training, tens of thousands of graphics processing units (GPUs) operate in synchrony, repeatedly switching among computation, communication, and checkpointing. These transitions produce rapid, periodic swings in the facility's electrical load on the order of tens to hundreds of megawatts~\cite{choukse2025power}. The North American Electric Reliability Corporation (NERC) has noted that large data center loads can alter existing power system oscillatory modes and induce forced subsynchronous oscillations, which could cause torsional damage to generator shafts and threaten grid stability~\cite{force2025characteristics}. To address this issue, NERC recommends that interconnection requirements specify thresholds for the magnitude of load changes, limits on upward and downward ramp rates, oscillation damping criteria, and limits on the amplitude and frequency of load oscillations~\cite{nerc2026risk}.
	
	A hybrid energy storage system (HESS) can reduce the impact of these load fluctuations on the grid and support the reliable operation of AI data centers~\cite{rahman2026energy}, for example through local control in each data hall to smooth total grid import~\cite{torell2026principles}. Model predictive control (MPC) uses predictions of the data center load over a finite horizon to schedule charging and discharging.
	Load prediction and MPC-based storage scheduling are
	often studied separately, e.g., \cite{mughees2025short,chen2026gmpc}.
	
	However, equally accurate load predictions can lead to different dispatch decisions.
	For example, when the data center load is close to the grid import budget,
	overpredicting the load can lead the controller to schedule more discharge than underpredicting it by the same amount.
	Training the load predictor should therefore account for how its predictions affect subsequent storage dispatch decisions.
	This is consistent with the principle of decision-focused learning (DFL) in machine
	learning~\cite{mandi2024dfl}, which connects prediction and control by training the predictor on the cost of the decisions its predictions induce.
	
	DFL has been applied to energy scheduling problems with promising results. For example, in~\cite{depoortere2026decision}, a photovoltaic power predictor is trained using the cost of a daily battery schedule that remains fixed throughout the day. In~\cite{yan2026predict}, workload prediction
	is integrated with spatiotemporal scheduling of AI data center
	tasks. They evaluate predictions through schedules
	constructed over a prescribed horizon, without explicitly
	accounting for successive MPC replanning during training.
	
	At each control interval, MPC uses the current state and load predictions to compute dispatch decisions over the prediction horizon. The executed control action affects the next state, which the controller uses when replanning at the next interval. A load prediction can therefore influence both current and subsequent dispatch decisions. Predictor training should account for these effects over the entire closed-loop rollout. The most closely related studies are~\cite{cheng2021data} and~\cite{persak2025forecast}, which train predictors through closed-loop rollouts to generate compressed predictions for networked control and electricity price predictions for battery arbitrage, respectively. However, both methods target continuous planning problems and rely on closed-form optimal solutions or off-the-shelf differentiable convex optimization layers. Closed-loop rollouts have also been used to tune MPC controllers~\cite{zuliani2025bpmpc} via a conservative-gradient method designed for strongly convex quadratic programs under the linear independence constraint qualification (LICQ).
	
	In the case of HESS dispatch, however, storage devices cannot charge and discharge simultaneously, which introduces discrete constraints and prevents direct application of these existing methods. In this paper, we develop a closed-loop DFL framework for training load predictors for HESS MPC. We first formulate dispatch as a mixed-integer quadratic program (MIQP) and, during training, replace it with a convex quadratic
	program (CQP) obtained by relaxing the binary charge--discharge
	restrictions and adding an auxiliary energy upper bound. This results in a nonsmooth closed-loop loss. To optimize this nonsmooth loss, we develop a conservative-gradient method based on a reduced Karush--Kuhn--Tucker (KKT) system for the CQP. To the best of our knowledge, this is the first study to train load predictors for AI data centers by minimizing a closed-loop MPC loss. Our main contributions are summarized below.
	\begin{itemize}
		\item We formulate MPC dispatch for the HESS as an
		MIQP and construct
		a CQP by relaxing binary
		charge--discharge constraints and adding an auxiliary
		energy upper bound. We establish sufficient conditions
		for charge--discharge complementarity and uniqueness,
		and derive a computable bound on the optimal-value
		gap to the original MIQP using the optimal values
		of two CQPs.
		
		\item We formulate predictor training as a closed-loop
		bilevel optimization problem that accounts for prediction,
		dispatch, execution, and state evolution. We develop a
		conservative-gradient algorithm to minimize realized
		operating costs and a terminal energy penalty.
		Under the stated assumptions and suitable diminishing
		step sizes, we establish convergence of loss values
		and conservative criticality of accumulation points
		for mini-batch updates.
		
		\item  We evaluate closed-loop DFL using held-out MIT Supercloud
		GPU power traces, showing mean realized dispatch cost reductions
		of 7.38\% and 8.25\% for 300-s and 600-s services,
		respectively, relative to mean squared error (MSE) training under the same MIQP
		controller.
	\end{itemize}
	
	\section{Storage Dispatch and MPC}
	\label{sec:storage-mpc}
	
	We consider a grid-connected AI data center equipped with a battery--supercapacitor HESS. Following the grid-mode-aware MPC formulation of~\cite{chen2026gmpc}, we use the current state and a sequence of load predictions to schedule charging and discharging at each control interval. The objective penalizes violations of the grid import budget, ramp-rate limit, and band-pass filter output limits. It also includes penalties for storage throughput and changes in device power, with an added MPC terminal cost. Table~\ref{tab:mpc-notation} summarizes the main notation.
	
	\subsection{Model Predictive Control}
	\label{sec:mpc-miqp}
	
	Let \(\mathcal I=\{b,s\}\) index the battery and the supercapacitor,
	and let \(\mathcal M=\{1,\ldots,M\}\) index the band-pass filters used
	to monitor selected frequency components. A service consists of
	\(T\) control intervals. The grid import budget \(B\ge0\) is fixed
	throughout the service and is enforced as a soft limit.
	At the beginning of interval \(t\), the controller observes the state
	\[
	\begin{aligned}
		\boldsymbol s_t={}
		\bigl(E_{b,t},E_{s,t},u_{b,t-1}^{\mathrm e},u_{s,t-1}^{\mathrm e}, g_{t-1},B,x_{1,t}^{\top},\ldots,x_{M,t}^{\top}\bigr)^{\top}.
	\end{aligned}
	\]
	Here \(E_{i,t}\) is the energy stored in device \(i\),
	\(x_{m,t}\in\R^2\) is the state of filter \(m\), and
	\(u_{i,t-1}^{\mathrm e}\) and \(g_{t-1}\) are the device net output
	and grid import realized in the preceding interval. These previous
	powers are included as the objective penalizes power changes.

    	\begin{table}[!t]
		\centering
		\footnotesize
		\setlength{\tabcolsep}{4pt}
		\caption{Main notation and time conventions.}
		\label{tab:mpc-notation}
		\begin{tabularx}{\linewidth}{@{}lY@{}}
			\toprule
			Symbol & Meaning \\
			\midrule
			\(t,k\) & Realized interval and prediction step \\
			\(T,H_t,\Delta\) & Service length, horizon, and interval \\
			\(\boldsymbol s_t\) & State (energies, prior powers, \(B\), filters) \\
			\(\widehat p_{t+k|t},p_t\) & Predicted load and measured load \\
			\(c_{i,k},d_{i,k},a_{i,k}\) & Planned charge/discharge powers and mode \\
			\(u_{i,k},g_k\) & Planned net device output and grid import \\
			\(E_{i,k},\mathbf E_k\) & Planned device energy and energy vector \\
			\(\eta_i^{\mathrm{ch}},\eta_i^{\mathrm{dis}}\) & Charging and discharging efficiencies \\
			\(x_{m,k}\) & Filter state \\
			\(B,r^{\max},\bar z_m\) & Grid import, ramp-rate, and filter limits \\
			\(\xi_k^p,\xi_k^r,\xi_{m,k}\) & Slacks for grid performance limits \\
			\(w_p,w_r,w_m\) & Penalty weights for grid violations \\
			\(\alpha_i,\beta_i,\lambda_f,\lambda_{\mathrm{end}}\) & Throughput, ramp, and terminal weights \\
			\(\boldsymbol y,\boldsymbol a\) & Continuous dispatch variables and modes \\
			\(\boldsymbol w_t^{\mathrm{ref}},\boldsymbol w_t\) & Reference powers and executed action \\
			\(c_{i,t}^{\mathrm e},d_{i,t}^{\mathrm e},u_{i,t}^{\mathrm e}\) & Executed charge, discharge, and net powers \\
			\bottomrule
		\end{tabularx}
	\end{table}
	
	Let \(\Delta>0\) be the control interval and \(H\) the maximum horizon; near the end of service we use a shrinking horizon \(H_t=\min\{H,T-t\}\)~\cite{rawlings2017model} with local index \(k\in\mathcal K_t=\{0,\ldots,H_t-1\}\) (\(k=0\) at \(t\), \(k=-1\) at \(t-1\)), and load predictions \(\widehat p_{t+k|t}\ge0\). Stacking the step-\(k\) charging, discharging, and slack variables into \(\boldsymbol y_k=(c_{b,k},d_{b,k},c_{s,k},d_{s,k},\xi_k^p,\xi_k^r,\xi_{1,k},\ldots,\xi_{M,k})^{\top}\), setting \(\boldsymbol y=(\boldsymbol y_0^{\top},\ldots,\boldsymbol y_{H_t-1}^{\top})^{\top}\), and collecting the \(2H_t\) binary modes \(a_{i,k}\) in \(\boldsymbol a\), the dispatch problem at interval \(t\) is
	\begin{subequations}\label{eq:mpc-problem}
		\begin{align}
			\underset{\boldsymbol y,\boldsymbol a}{\operatorname{min}}\quad
			&\Delta\sum_{k\in\mathcal K_t}\ell_k(\boldsymbol y)
			+V_f(\mathbf E_{H_t}), \label{eq:mpc-objective}\\
			\text{s.t.}\quad &\boldsymbol y\in\R_+^{(6+M)H_t},\quad \boldsymbol a\in\{0,1\}^{2H_t}, \label{eq:mpc-domain}\\
			&E_{i,0}=E_{i,t},\quad x_{m,0}=x_{m,t}, \label{eq:mpc-initial-state}\\
			&u_{i,-1}=u_{i,t-1}^{\mathrm e},\quad g_{-1}=g_{t-1}, \label{eq:mpc-previous-powers}\\
			&u_{i,k}=d_{i,k}-c_{i,k},\quad g_k=\widehat p_{t+k|t}-\sum_{i\in\mathcal I}u_{i,k}, \label{eq:mpc-power-balance}\\
			&E_{i,k+1}=E_{i,k}+\Delta
			\left(\eta_i^{\mathrm{ch}}c_{i,k}
			-\frac{d_{i,k}}{\eta_i^{\mathrm{dis}}}\right), \label{eq:mpc-energy-dynamics}\\
			&c_{i,k}\le\overline P_i^{\mathrm{ch}}a_{i,k},\quad
			d_{i,k}\le\overline P_i^{\mathrm{dis}}(1-a_{i,k}), \label{eq:mpc-charge-mode}\\
			&\underline E_i\le E_{i,k+1}\le\overline E_i,\quad g_k\ge0, \label{eq:mpc-hard-limits}\\
			&g_k\le B+\xi_k^p, \label{eq:mpc-import-slack}\\
			&-r^{\max}-\xi_k^r\le
			\frac{g_k-g_{k-1}}{\Delta}\le r^{\max}+\xi_k^r, \label{eq:mpc-ramp-slack}\\
			&x_{m,k+1}=A_{f,m}x_{m,k}+B_{f,m}g_k, \label{eq:mpc-filter-dynamics}\\
			&-\bar z_m-\xi_{m,k}\le C_{f,m}x_{m,k}\le\bar z_m+\xi_{m,k}. \label{eq:mpc-modal-slack}
		\end{align}
	\end{subequations}
	The indexed constraints apply to every \(i\in\mathcal I\), \(m\in\mathcal M\), and \(k\in\mathcal K_t\), with \(\mathbf E_{H_t}=(E_{b,H_t},E_{s,H_t})^{\top}\). Here \(p_t\) denotes the measured electrical load of the data center averaged over interval \(t\) (excluding HESS charging and discharging), and \(\widehat p_{t+k|t}\) predicts \(p_{t+k}\) before interval \(t\). For each device \(i\), the positive constants \(\overline P_i^{\mathrm{ch}},\overline P_i^{\mathrm{dis}}\) are its charging and discharging power ratings, \(\eta_i^{\mathrm{ch}},\eta_i^{\mathrm{dis}}\in(0,1]\) are the corresponding efficiencies, and its energy limits satisfy \(0\le\underline E_i<\overline E_i<\infty\) with initial energy in \([\underline E_i,\overline E_i]\). The nonnegative constants \(r^{\max}\) and \(\bar z_m\) are the grid ramp-rate limit and filter-output thresholds, while \(\xi_k^p,\xi_k^r,\xi_{m,k}\) are the corresponding violation slacks. The cost terms \(\ell_k,V_f\) and filter matrices \(A_{f,m},B_{f,m},C_{f,m}\) are specified below.
	
	\paragraph{Operating and Terminal Costs}
	The stage cost rate is
	\begin{multline}
		\ell_k(\boldsymbol y)
		=w_p(\xi_k^p)^2+w_r(\xi_k^r)^2
		+\sum_{m\in\mathcal M}w_m\xi_{m,k}^2\\
		+\sum_{i\in\mathcal I}\!\left[\alpha_i
		\left(\eta_i^{\mathrm{ch}}c_{i,k}
		+\frac{d_{i,k}}{\eta_i^{\mathrm{dis}}}\right)
		+\beta_i
		\left(\frac{u_{i,k}-u_{i,k-1}}{\Delta}\right)^2\right].
		\label{eq:mpc-stage-cost}
	\end{multline}
	The weights \(w_p,w_r,w_m>0\) penalize violations of the grid
	performance limits. The coefficients \(\alpha_i\ge0\) penalize
	energy throughput, and \(\beta_i\ge0\) discourage abrupt changes
	in device output. Multiplication by \(\Delta\) converts this rate
	into the cost incurred over one interval.
	
	Since the energy storage system may need to continue operating beyond the current
	MPC prediction horizon, to account
	for the value of the remaining energy, we use
	\begin{equation}
		V_f(\mathbf E)=\lambda_f\sum_{i\in\mathcal I}
		\left(\frac{E_i}{E_i^{\mathrm{nom}}}
		-\rho^{\mathrm{ref}}\right)^2,
		\label{eq:mpc-terminal-cost}
	\end{equation}
	where \(\mathbf E=(E_b,E_s)^{\top}\),
	\(E_i^{\mathrm{nom}}>0\) is the nominal energy capacity,
	\(\rho^{\mathrm{ref}}\) is the target state of charge (SOC), and
	\(\lambda_f\ge0\). 
	
	\paragraph{Storage Feasibility and Grid Performance}
	Equations \eqref{eq:mpc-initial-state}--\eqref{eq:mpc-energy-dynamics}
	set initial states and previous realized powers and define net outputs
	\(u_{i,k}\) (positive for discharge), grid import \(g_k\), and stored
	energies. Constraints \eqref{eq:mpc-domain} and
	\eqref{eq:mpc-charge-mode} enforce power ratings and preclude
	simultaneous charging and discharging, while
	\eqref{eq:mpc-import-slack}, \eqref{eq:mpc-ramp-slack}, and
	\eqref{eq:mpc-modal-slack} capture grid-performance violations.
	
	\paragraph{Selected Frequency Components}
	For band-pass filter \(m\) with center frequency \(f_m>0\)
	(\(\omega_m=2\pi f_m\)) and damping ratio \(\zeta_m>0\), holding
	\(g_k\) constant over each interval~\cite{chen2026gmpc} gives
	\(C_{f,m}=[0\;\;2\zeta_m\omega_m]\) and the matrices in
	\eqref{eq:mpc-filter-dynamics}--\eqref{eq:mpc-modal-slack}:
	\begin{gather*}
		A_{c,m}=\begin{bmatrix}0&1\\-\omega_m^2&-2\zeta_m\omega_m\end{bmatrix},\qquad
		B_c=\begin{bmatrix}0\\1\end{bmatrix},\\
		A_{f,m}=e^{A_{c,m}\Delta},\qquad
		B_{f,m}=\int_0^{\Delta}e^{A_{c,m}\tau}B_c\,\mathrm d\tau.
	\end{gather*}
	
	The planned charging and discharging powers for the first step
	serve as the reference powers for the current interval. The dispatch problem
	is solved again at the next interval using the updated state.
	Letting \(\mathcal F_t^{\mathrm{MIQP}}\) be the feasible set of \eqref{eq:mpc-problem} and \(J_t(\boldsymbol y):=\Delta\sum_{k\in\mathcal K_t}\ell_k(\boldsymbol y)+V_f(\mathbf E_{H_t})\) its convex quadratic objective gives the MIQP
	\begin{equation}
		J^{\star}_{\mathrm{MIQP}}=
		\min_{(\boldsymbol y,\boldsymbol a)\in\mathcal F_t^{\mathrm{MIQP}}}
		J_t(\boldsymbol y).
		\label{prob:miqp}
	\end{equation}
	
	\subsection{A Convex Formulation with an Auxiliary Energy Bound}
	\label{sec:mpc-relaxation}
	
	To avoid binary variables during training and reduce the computational
	cost of the MIQP, we combine a convex-hull relaxation of the binary
	charge--discharge restrictions with an auxiliary upper bound on stored
	energy.
	
	Fix a device \(i\) and a prediction step \(k\). For binary \(a_{i,k}\),
	constraints \eqref{eq:mpc-domain} and \eqref{eq:mpc-charge-mode}
	restrict \((c_{i,k},d_{i,k})\) to two line segments joining \((0,0)\)
	to \((\overline P_i^{\mathrm{ch}},0)\) and
	\((0,\overline P_i^{\mathrm{dis}})\), respectively. Their convex hull
	is the triangle of vertices \((0,0)\),
	\((\overline P_i^{\mathrm{ch}},0)\), and
	\((0,\overline P_i^{\mathrm{dis}})\), described by the linear
	inequalities~\cite{pozo2023convex} as follows:
	\begin{equation}
		c_{i,k}\ge0,\quad d_{i,k}\ge0,\quad
		\frac{c_{i,k}}{\overline P_i^{\mathrm{ch}}}
		+\frac{d_{i,k}}{\overline P_i^{\mathrm{dis}}}\le1.
		\label{eq:relax-power}
	\end{equation}
	
	Under \eqref{eq:relax-power} alone, feasible plans may still have
	\(h_{i,k}:=\min\{c_{i,k},d_{i,k}\}>0\) for some \(i,k\). Subtracting
	\(h_{i,k}\) from both powers gives
	\((c_{i,k}-h_{i,k},\,d_{i,k}-h_{i,k})\), which restores
	charge--discharge complementarity while preserving
	\(u_{i,k}=d_{i,k}-c_{i,k}\). However, removing \(h_{i,k}\) eliminates
	its conversion losses and, by \eqref{eq:mpc-energy-dynamics}, increases
	the step-\(k\) energy increment by
	\(\Delta(1/\eta_i^{\mathrm{dis}}-\eta_i^{\mathrm{ch}})h_{i,k}\ge0\);
	accumulated over the horizon, these increases can push the stored energy
	above \(\overline E_i\) even when \(E_{i,k+1}\le\overline E_i\) held
	beforehand.
	
	To address this issue, following the auxiliary-energy construction of~\cite{nazir2023dispatch}, we construct an upper
	bound on stored energy that depends only on the net powers
	\(u_{i,k}\). Specifically, we define
	\begin{equation}
		\chi_i=\frac12\left(\eta_i^{\mathrm{ch}}
		+\frac1{\eta_i^{\mathrm{dis}}}\right),\qquad
		\psi_i=\frac12\left(\frac1{\eta_i^{\mathrm{dis}}}
		-\eta_i^{\mathrm{ch}}\right)\ge0.
		\label{eq:energy-coefficients}
	\end{equation}
	Since \(\eta_i^{\mathrm{ch}}=\chi_i-\psi_i\) and
	\(1/\eta_i^{\mathrm{dis}}=\chi_i+\psi_i\), using
	\(u_{i,k}=d_{i,k}-c_{i,k}\) gives
	\[
	\begin{aligned}
		\eta_i^{\mathrm{ch}}c_{i,k}-\frac{d_{i,k}}{\eta_i^{\mathrm{dis}}}
		=-\chi_i u_{i,k}-\psi_i(c_{i,k}+d_{i,k}).
	\end{aligned}
	\]
	Substituting this identity into \eqref{eq:mpc-energy-dynamics} and
	summing over \(k=0,\ldots,\ell-1\) with \(E_{i,0}=E_{i,t}\) yields
	\[
	E_{i,\ell}=E_{i,t}-\Delta\chi_i
	\sum_{k=0}^{\ell-1}u_{i,k}
	-\Delta\psi_i\sum_{k=0}^{\ell-1}(c_{i,k}+d_{i,k}).
	\]
	Since \(\psi_i\ge0\) and \(c_{i,k},d_{i,k}\ge0\), dropping the last
	term yields an affine auxiliary trajectory \(E^U_{i,\ell}\ge E_{i,\ell}\)
	that depends only on \(u_{i,k}\) and therefore remains unchanged when
	\(h_{i,k}\) is subtracted. Imposing
	\begin{equation}
		E^U_{i,\ell}:=E_{i,t}-\Delta\chi_i
		\sum_{k=0}^{\ell-1}u_{i,k}\le\overline E_i,
		\quad \ell=1,\ldots,H_t,
		\label{eq:relax-energy-upper}
	\end{equation}
	with \(E^U_{i,0}=E_{i,t}\), ensures that the stored energy stays within
	\(\overline E_i\) after restoring complementarity. Combining
	\eqref{eq:relax-energy-upper} with the convex-hull relaxation
	\eqref{eq:relax-power} gives the following CQP:
	\begin{equation}
		\begin{aligned}
			J^\star_{\mathrm{CQP}}
			={}&\min_{\boldsymbol y}\ J_t(\boldsymbol y)\\
			\text{s.t.}\quad
			&\boldsymbol y\in\mathbb R_+^{(6+M)H_t},\eqref{eq:mpc-initial-state}
			\text{--}\eqref{eq:mpc-energy-dynamics},\eqref{eq:mpc-hard-limits}
			\text{--}\eqref{eq:mpc-modal-slack},\eqref{eq:relax-power},
			\eqref{eq:relax-energy-upper}.
		\end{aligned}
		\label{prob:cqp}
	\end{equation}
	
	Let \(\mathcal F_t^{\mathrm{CQP}}\) denote its feasible set.
	The following proposition gives a sufficient condition
	under which every CQP optimal point satisfies charge--discharge
	complementarity.
	
	\begin{proposition}[Charge--discharge complementarity]
		\label{prop:optimal-exclusivity}
		For each \(i\in\mathcal I\), let
		$
		L_i:=\frac{2\lambda_f}{E_i^{\mathrm{nom}}}
		\max\left\{0,\frac{\overline E_i}{E_i^{\mathrm{nom}}}
		-\rho^{\mathrm{ref}}\right\}.
		$
		Suppose that
		\begin{equation}
			\alpha_i\chi_i>L_i\psi_i,\qquad i\in\mathcal I.
			\label{eq:relax-exactness}
		\end{equation}
		Then every optimal point of \eqref{prob:cqp} satisfies
		\(c_{i,k}d_{i,k}=0\) for all \(i\in\mathcal I\) and
		\(k\in\mathcal K_t\).
	\end{proposition}
	
	\begin{proof}
		Zero storage powers with sufficiently large slacks yield a feasible
		point, and the power bounds together with positive quadratic slack
		penalties make every nonempty objective sublevel set compact; hence
		\eqref{prob:cqp} attains its minimum. Let \(\boldsymbol y^\star\) be an
		optimal point and set \(h_{i,k}:=\min\{c^\star_{i,k},d^\star_{i,k}\}\).
		Form \(\boldsymbol y^\circ\) by keeping the slacks of
		\(\boldsymbol y^\star\) and setting
		\(c^\circ_{i,k}=c^\star_{i,k}-h_{i,k}\) and
		\(d^\circ_{i,k}=d^\star_{i,k}-h_{i,k}\), which satisfies
		\eqref{eq:relax-power} and charge--discharge complementarity. Because
		\(\boldsymbol y^\circ\) preserves all net powers \(u^\star_{i,k}\), the
		grid import, filter states, and auxiliary energies \(E^U_{i,\ell}\) are
		unchanged, so all grid constraints remain satisfied. Moreover, since
		\(c^\circ_{i,k}+d^\circ_{i,k}=c^\star_{i,k}+d^\star_{i,k}-2h_{i,k}\),
		the energy identity above gives
		\(E^\circ_{i,\ell}-E^\star_{i,\ell}=2\Delta\psi_i\sum_{k=0}^{\ell-1}h_{i,k}\ge0\)
		and \(\underline E_i\le E^\star_{i,\ell}\le E^\circ_{i,\ell}\le E^U_{i,\ell}\le\overline E_i\),
		so \(\boldsymbol y^\circ\) is feasible for \eqref{prob:cqp}.
		
		The grid and device ramp penalties are unchanged because they depend
		only on the retained slacks and net powers. For each device \(i\),
		throughput cost decreases by
		\(2\Delta\alpha_i\chi_i\sum_{k\in\mathcal K_t}h_{i,k}\), while by the
		derivative bound defining \(L_i\), the terminal cost increases by at
		most
		\(L_i(E^\circ_{i,H_t}-E^\star_{i,H_t})=2\Delta L_i\psi_i\sum_{k\in\mathcal K_t}h_{i,k}\).
		Consequently,
		\[
		J_t(\boldsymbol y^\circ)-J_t(\boldsymbol y^\star)
		\le -2\Delta\sum_{i\in\mathcal I}(\alpha_i\chi_i-L_i\psi_i)
		\sum_{k\in\mathcal K_t}h_{i,k}.
		\]
		If any \(h_{i,k}>0\), \eqref{eq:relax-exactness} implies
		\(J_t(\boldsymbol y^\circ)<J_t(\boldsymbol y^\star)\), contradicting
		optimality. Hence all \(h_{i,k}\) vanish.
	\end{proof}
	
	\begin{remark}
		Without changing the net powers \(u_{i,k}\), simultaneous charging
		and discharging adds throughput cost while lowering \(E_{i,H_t}\)
		through conversion losses, which can reduce \(V_f\) only when
		\(E_{i,H_t}>\rho^{\mathrm{ref}}E_i^{\mathrm{nom}}\).
		Condition~\eqref{eq:relax-exactness} ensures that this extra
		throughput cost strictly exceeds the largest possible reduction in
		\(V_f\) over \([\underline E_i,\overline E_i]\); in particular, it
		holds automatically when \(\lambda_f=0\) (so \(L_i=0\)) and
		\(\alpha_i>0\). Because \(L_i\) is a worst-case slope bound,
		\eqref{eq:relax-exactness} is sufficient but not necessary; we
		assume it holds hereafter.
	\end{remark}
	Fix \(t\), its horizon \(H_t\), and the physical and cost
	coefficients. Let \(\widehat{\boldsymbol p}_t\) collect the load predictions
	\(\widehat p_{t+k|t}\) for \(k\in\mathcal K_t\).
	In matrix products,
	\(\bigl(\widehat{\boldsymbol p}_t,\boldsymbol s_t\bigr)\) denotes the
	column vector formed by stacking the prediction vector above the current state.
	Eliminating the affine state and power relations
	and omitting objective terms independent of \(\boldsymbol y\)
	gives the following matrix form of CQP \eqref{prob:cqp}.
	\begin{equation}
		\begin{aligned}
			\underset{\boldsymbol y}{\operatorname{min}}\quad
			&\tfrac12\boldsymbol y^{\top}Q\boldsymbol y
			+\Bigl(\boldsymbol q_0+
			C\bigl(\widehat{\boldsymbol p}_t,\boldsymbol s_t\bigr)
			\Bigr)^{\top}\boldsymbol y\\
			\text{s.t.}\quad
			&G\boldsymbol y\le\boldsymbol b_0+
			F\bigl(\widehat{\boldsymbol p}_t,\boldsymbol s_t\bigr).
		\end{aligned}
		\label{eq:cqp-parametric}
	\end{equation}
	Here \(Q\succeq0\), and \(Q,G,C,F,\boldsymbol q_0,\boldsymbol b_0\)
	are constant for the fixed horizon. The inequality system includes
	all nonnegativity constraints on \(\boldsymbol y\). Let
	\(\mathcal P\) be the set of feasible inputs with nonnegative
	load predictions, \(E_{i,t}\in[\underline E_i,\overline E_i]\), and
	\(B\ge0\); the remaining state entries are finite input data.
	It is a polyhedron obtained by projecting the
	joint affine constraints onto the coordinates of
	\(\bigl(\widehat{\boldsymbol p}_t,\boldsymbol s_t\bigr)\).
	
	\begin{proposition}[Uniqueness of the CQP optimal point]
		\label{prop:cqp-unique}
		Suppose that \(w_p,w_r,w_m>0\), \(\beta_i>0\) for each device,
		\(\lambda_f\ge0\), and \eqref{eq:relax-exactness} holds. Then
		\eqref{prob:cqp} has a unique optimal point
		\(\boldsymbol y^\star(\widehat{\boldsymbol p}_t,\boldsymbol s_t)\)
		for every \((\widehat{\boldsymbol p}_t,\boldsymbol s_t)\in\mathcal P\).
	\end{proposition}
	\begin{proof}
		As shown in the proof of Proposition~\ref{prop:optimal-exclusivity}, an
		optimal point exists. Let \(\boldsymbol y^1,\boldsymbol y^2\) be optimal
		points at the same input and set
		\(\boldsymbol h=\boldsymbol y^1-\boldsymbol y^2\). Since their midpoint
		is feasible and satisfies
		$
		J_t\!\left(\frac{\boldsymbol y^1+\boldsymbol y^2}{2}\right)
		=\frac{J_t(\boldsymbol y^1)+J_t(\boldsymbol y^2)}2
		-\frac18\boldsymbol h^{\top}Q\boldsymbol h,$
		optimality gives \(\boldsymbol h^{\top}Q\boldsymbol h=0\), so every
		quadratic penalty vanishes at \(\boldsymbol h\). Because
		\(w_p,w_r,w_m>0\) and \(\beta_i>0\) with fixed \(u_{i,-1}\), all slack
		and net-power perturbations vanish:
		\begin{equation}
			\boldsymbol h^{\top}Q\boldsymbol h=0
			\quad\Longrightarrow\quad
			\begin{cases}
				\boldsymbol h_\xi=0,\\
				h_{d_{i,k}}=h_{c_{i,k}},&i\in\mathcal I,\ k\in\mathcal K_t,
			\end{cases}
			\label{eq:cqp-zero-curvature}
		\end{equation}
		where \(\boldsymbol h_\xi,h_{c_{i,k}},h_{d_{i,k}}\) are the slack,
		charging, and discharging components of \(\boldsymbol h\). Thus
		\(\boldsymbol y^1\) and \(\boldsymbol y^2\) have the same slacks and net
		powers \(u_{i,k}\). By Proposition~\ref{prop:optimal-exclusivity}, both
		satisfy \(c_{i,k}d_{i,k}=0\), so
		\[
		c_{i,k}=[-u_{i,k}]_+,\qquad d_{i,k}=[u_{i,k}]_+,
		\]
		with \([a]_+=\max\{a,0\}\), and hence \(\boldsymbol y^1=\boldsymbol y^2\).
	\end{proof}
	
	The CQP combines two changes to the original model: convexifying
	the power constraints enlarges the feasible set, whereas imposing
	the auxiliary energy upper bound restricts it. To identify the effect of
	the latter, let \(J^{\star}_{\mathrm{MIQP},U}\) be the MIQP optimal
	value with \eqref{eq:relax-energy-upper} added, and let
	\(J^{\star}_{\triangle}\) be the CQP optimal value with \eqref{eq:relax-energy-upper}
	removed. The following theorem characterizes the relationship
	between these values.
	
	\begin{theorem}[Optimal values and a computable cost bound]
		\label{cor:optimal-values}
		Suppose that condition \eqref{eq:relax-exactness} holds. Then
		\begin{equation}
			J^{\star}_{\triangle}\le J^{\star}_{\mathrm{MIQP}}
			\le J^{\star}_{\mathrm{MIQP},U}=J^{\star}_{\mathrm{CQP}},
			\label{eq:optimal-value-order}
		\end{equation}
		so \(0\le J^{\star}_{\mathrm{CQP}}-J^{\star}_{\mathrm{MIQP}}
		\le J^{\star}_{\mathrm{CQP}}-J^{\star}_{\triangle}\).
		If an optimal point of the original MIQP satisfies
		\eqref{eq:relax-energy-upper}, then
		\(J^{\star}_{\mathrm{CQP}}=J^{\star}_{\mathrm{MIQP}}\).
	\end{theorem}
	\begin{proof}
		Since every MIQP-feasible pair satisfies \eqref{eq:relax-power} and
		adding \eqref{eq:relax-energy-upper} restricts the MIQP feasible set,
		\[
		J^{\star}_{\triangle}\le J^{\star}_{\mathrm{MIQP}}
		\le J^{\star}_{\mathrm{MIQP},U},\qquad
		J^{\star}_{\mathrm{CQP}}\le J^{\star}_{\mathrm{MIQP},U}.
		\]
		Conversely, by Proposition~\ref{prop:optimal-exclusivity}, any CQP
		optimal point satisfies \(c_{i,k}d_{i,k}=0\); setting \(a_{i,k}=1\) if
		\(c_{i,k}>0\) and \(a_{i,k}=0\) otherwise yields a feasible point of the
		MIQP with \eqref{eq:relax-energy-upper} and the same objective value.
		Hence \(J^{\star}_{\mathrm{MIQP},U}\le J^{\star}_{\mathrm{CQP}}\),
		proving \eqref{eq:optimal-value-order}.
		If an original MIQP optimal point already satisfies
		\eqref{eq:relax-energy-upper}, then
		\(J^{\star}_{\mathrm{MIQP}}=J^{\star}_{\mathrm{MIQP},U}\), giving the
		last claim by \eqref{eq:optimal-value-order}.
	\end{proof}
	\section{Closed-Loop Predictor Training}
	\label{sec:closed-loop-dfl}
	
	\subsection{Dispatch Over a Training Episode}
	\label{sec:dfl-feedback}
	
	In closed-loop training, each training sample is a finite-length
	operating trajectory—called a training episode—spanning \(T\)
	consecutive control intervals. Each episode consists of a recorded
	sequence of nonnegative true loads \(p_0,\ldots,p_{T-1}\), the
	preceding measurements required to initialize the load history, and an
	admissible initial state.
	At the beginning of interval \(t\), the predictor receives the load
	history \(\hist_t\), the current system state \(\boldsymbol s_t\),
	and the service timing information \(\tau_t\), including the
	remaining service time. 
	
	The predictor \(f_\theta\), with parameters
	\(\theta\in\R^{n_\theta}\) shared across all intervals and episodes,
	returns \(H\) strictly positive load predictions. The controller
	uses the first \(H_t\) predictions,
	\begin{equation}
		\widehat{\boldsymbol p}_t
		=f_\theta^{H_t}(\hist_t,\boldsymbol s_t,\tau_t)
		=\bigl(\widehat p_{t+k|t}\bigr)_{k\in\mathcal K_t},
		\label{eq:dfl-forecast}
	\end{equation}
	where \(f_\theta^{H_t}\) denotes the restriction of the predictor
	output to the current prediction horizon.
	
	During training, dispatch decisions are obtained from CQP
	\eqref{prob:cqp}, whose objective and feasible set at
	\((\widehat{\boldsymbol p}_t,\boldsymbol s_t)\) are denoted by
	\(J_t(\boldsymbol y;\widehat{\boldsymbol p}_t,\boldsymbol s_t)\) and
	\(\mathcal F_t^{\mathrm{CQP}}(\widehat{\boldsymbol p}_t,\boldsymbol s_t)\).
	Its optimal point
	\(\boldsymbol y^\star(\widehat{\boldsymbol p}_t,\boldsymbol s_t)\)
	determines the first-step reference powers
	\(\boldsymbol w_t^{\mathrm{ref}}=P_0\boldsymbol y^\star(\widehat{\boldsymbol p}_t,\boldsymbol s_t)\),
	where \(P_0\) selects the step-\(0\) charging and discharging powers,
	denoted by \(c_{i,t}^{\mathrm{ref}}\) and \(d_{i,t}^{\mathrm{ref}}\).
	
	Because MPC computes the reference powers from predicted loads rather
	than the true load, prediction errors may require adjusting these
	powers during execution to satisfy physical and operational
	constraints~\cite{kull2021field}. To model this adjustment, we use an
	execution map \(\mathcal R\) to obtain the executed control action from
	the reference powers and the true load \(p_t\), and a transition map
	\(\Phi\) to represent the evolution to the next system state:
	\begin{equation}
		\boldsymbol w_t
		=\mathcal R(\boldsymbol w_t^{\mathrm{ref}},p_t),
		\qquad
		\boldsymbol s_{t+1}
		=\Phi(\boldsymbol s_t,\boldsymbol w_t,p_t).
		\label{eq:dfl-closed-loop-transition}
	\end{equation}
	Here,
	\(\boldsymbol w_t
	=(c_{b,t}^{\mathrm e},d_{b,t}^{\mathrm e},
	c_{s,t}^{\mathrm e},d_{s,t}^{\mathrm e})^\top\)
	collects the executed battery and supercapacitor powers.
	
	In this paper, we consider an execution map \(\mathcal R\) that enforces
	the no-export constraint (\(g_t\ge0\))~\cite{kull2021field}.
	Specifically, when the true load is lower than predicted, the total
	reference discharging power may exceed the true load plus the total
	reference charging power. To prevent power export to the grid,
	\(\mathcal R\) keeps the reference charging powers unchanged and scales
	both reference discharging powers by the same factor:
	\begin{equation}
		\begin{gathered}
			c_{i,t}^{\mathrm e}=c_{i,t}^{\mathrm{ref}},\qquad
			d_{i,t}^{\mathrm e}=\gamma_t d_{i,t}^{\mathrm{ref}},\\
			\gamma_t=
			\begin{cases}
				\displaystyle\min\!\left\{1,
				\frac{p_t+\sum_{i'\in\mathcal I}c_{i',t}^{\mathrm{ref}}}
				{\sum_{i'\in\mathcal I}d_{i',t}^{\mathrm{ref}}}\right\},
				&\displaystyle\sum_{i'\in\mathcal I}d_{i',t}^{\mathrm{ref}}>0,\\[6pt]
				1,&\text{otherwise}.
			\end{cases}
		\end{gathered}
		\label{eq:dfl-execution-guard}
	\end{equation}
	Since the true load and reference powers are nonnegative,
	\(0\le\gamma_t\le1\) and the resulting grid import is
	\(g_t=[p_t+\sum_{i\in\mathcal I}(c_{i,t}^{\mathrm{ref}}-d_{i,t}^{\mathrm{ref}})]_+\ge0\),
	with \(g_t=0\) whenever \(\gamma_t<1\).
	
	Assuming the storage devices deliver \(\boldsymbol w_t\) over interval
	\(t\), the transition map \(\Phi\) in
	\eqref{eq:dfl-closed-loop-transition} updates the net outputs, grid
	import, stored energies, and filter states for \(i\in\mathcal I\) and
	\(m\in\mathcal M\) via
	\begin{equation}
		\begin{aligned}
			u_{i,t}^{\mathrm e}
			&=d_{i,t}^{\mathrm e}-c_{i,t}^{\mathrm e},\qquad
			g_t=p_t-\sum_{i\in\mathcal I}u_{i,t}^{\mathrm e},\\
			E_{i,t+1}
			&=E_{i,t}+\Delta\left(
			\eta_i^{\mathrm{ch}}c_{i,t}^{\mathrm e}
			-\frac{d_{i,t}^{\mathrm e}}{\eta_i^{\mathrm{dis}}}\right),\\
			x_{m,t+1}
			&=A_{f,m}x_{m,t}+B_{f,m}g_t,
		\end{aligned}
		\label{eq:dfl-realized-dynamics}
	\end{equation}
	yielding
	\(\boldsymbol s_{t+1}=\bigl(\mathbf E_{t+1}^{\top},u_{b,t}^{\mathrm e},u_{s,t}^{\mathrm e},g_t,B,x_{1,t+1}^{\top},\ldots,x_{M,t+1}^{\top}\bigr)^{\top}\).
	
	\subsection{Operating Cost and Bilevel Formulation}
	\label{sec:dfl-bilevel}
	
	We evaluate \eqref{eq:mpc-stage-cost} with the measured load and
	the executed control action to obtain the realized operating cost
	in interval \(t\)
	\begin{equation}
		\begin{aligned}
			\mathcal C(\boldsymbol s_t,\boldsymbol w_t,p_t)
			=\Biggl\{&
			w_p[g_t-B]_+^2
			+w_r\left[\left|\frac{g_t-g_{t-1}}{\Delta}\right|
			-r^{\max}\right]_+^2\\
			&+\sum_{m\in\mathcal M}w_m
			[|C_{f,m}x_{m,t}|-\bar z_m]_+^2\\
			&+\sum_{i\in\mathcal I}\alpha_i\left(
			\eta_i^{\mathrm{ch}}c_{i,t}^{\mathrm e}
			+\frac{d_{i,t}^{\mathrm e}}{\eta_i^{\mathrm{dis}}}\right)\\
			&+\sum_{i\in\mathcal I}\beta_i
			\left(\frac{u_{i,t}^{\mathrm e}-u_{i,t-1}^{\mathrm e}}{\Delta}\right)^2
			\Biggr\}\Delta.
		\end{aligned}
		\label{eq:dfl-realized-cost}
	\end{equation}
	
	For episode \(j\), the training loss accumulates these operating
	costs and includes a terminal energy penalty on deviations of the
	final energies \(\mathbf E_T^{(j)}\) from the prescribed
	targets \(\mathbf E_{\mathrm{tar}}^{(j)}\):
	\begin{equation}
		\begin{aligned}
			\mathcal J^{(j)}
			&=\sum_{t=0}^{T-1}
			\mathcal C(\boldsymbol s_t^{(j)},
			\boldsymbol w_t^{(j)},p_t^{(j)})
			+\Psi(\mathbf E_T^{(j)},\mathbf E_{\mathrm{tar}}^{(j)}),\\
			\Psi(\mathbf E,\mathbf E_{\mathrm{tar}})
			&=\lambda_{\mathrm{end}}\sum_{i\in\mathcal I}
			\left(\frac{E_i-E_{\mathrm{tar},i}}
			{E_i^{\mathrm{nom}}}\right)^2,
			\quad\lambda_{\mathrm{end}}\ge0.
		\end{aligned}
		\label{eq:dfl-trajectory-cost}
	\end{equation}
	
	Under Proposition~\ref{prop:cqp-unique}, the CQP~\eqref{prob:cqp} has a
	unique optimal point for every
	\((\widehat{\boldsymbol p}_t,\boldsymbol s_t)\in\mathcal P\).
	For episode \(j\) with fixed true loads and initial state
	\(\bar{\boldsymbol s}_0^{(j)}\), \(\theta\) determines the
	predictions, dispatch decisions from \eqref{prob:cqp}, executed control
	actions via \(\mathcal R\), and next states via \(\Phi\). By recursive
	feasibility, the closed-loop rollout and episode loss
	\(\mathcal J^{(j)}(\theta)\) are uniquely determined by \(\theta\).
	
\begin{figure}[!htbp]
		\centering
		\includegraphics[width=\columnwidth]{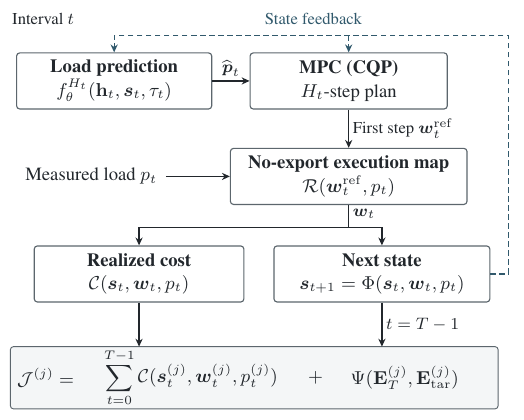}
		\caption{Closed-loop rollout for a training episode.}
		\label{fig:closed-loop-loss}
	\end{figure}

	Let \(\mathcal D_{\mathrm{train}}\) denote the set of
	training episodes with fixed weights \(\omega_j\ge0\) satisfying
	\(\sum_{j\in\mathcal D_{\mathrm{train}}}\omega_j=1\). Incorporating
	the closed-loop rollout into training yields the bilevel optimization
	\begin{subequations}\label{prob:dfl-bilevel}
		\begin{align}
			\min_{\theta}\quad&
			\mathcal L(\theta):=\sum_{j\in\mathcal D_{\mathrm{train}}}
			\omega_j\mathcal J^{(j)}(\theta)
			\label{eq:dfl-upper-objective}\\
			\text{s.t.}\quad&
			\boldsymbol s_0^{(j)}
			=\bar{\boldsymbol s}_0^{(j)},
			\label{eq:dfl-initial-state}\\
			&\widehat{\boldsymbol p}_t^{(j)}
			=f_\theta^{H_t}
			(\hist_t^{(j)},\boldsymbol s_t^{(j)},\tau_t),
			\label{eq:dfl-upper-forecast}\\
			&\boldsymbol y_t^{(j)}
			\in\argmin_{\boldsymbol y\in
				\mathcal F_t^{\mathrm{CQP}}(\widehat{\boldsymbol p}_t^{(j)},\boldsymbol s_t^{(j)})}
			J_t(\boldsymbol y;\widehat{\boldsymbol p}_t^{(j)},\boldsymbol s_t^{(j)}),
			\label{eq:dfl-lower-optimality}\\
			&\boldsymbol w_t^{(j)}
			=\mathcal R(P_0\boldsymbol y_t^{(j)},p_t^{(j)}),
			\label{eq:dfl-upper-execution}\\
			&\boldsymbol s_{t+1}^{(j)}
			=\Phi(\boldsymbol s_t^{(j)},
			\boldsymbol w_t^{(j)},p_t^{(j)}).
			\label{eq:dfl-upper-dynamics}
		\end{align}
	\end{subequations}
	Constraints \eqref{eq:dfl-initial-state}--\eqref{eq:dfl-upper-dynamics}
	apply to all \(j\in\mathcal D_{\mathrm{train}}\) and
	\(t=0,\ldots,T-1\); their variables are implicitly determined by
	\(\theta\), with this dependence suppressed for readability.
	Fig.~\ref{fig:closed-loop-loss} summarizes how the executed control
	actions and state feedback determine the loss for one training episode.
	Note that \(\mathcal L(\theta)\) is generally nonsmooth in \(\theta\):
	each rollout passes through the lower-level CQP
	\eqref{eq:dfl-lower-optimality}, the execution map
	\(\mathcal R\) in \eqref{eq:dfl-upper-execution}, and possibly a nonsmooth
	predictor \(f_\theta^{H_t}\). Consequently, \(\mathcal L(\theta)\) is
	not differentiable everywhere, and ordinary gradient methods do not
	directly apply to minimizing it.
	
	\section{Training with Conservative Gradients}
	\label{sec:dfl-differentiation}
	To minimize the nonsmooth closed-loop loss \(\mathcal L(\theta)\) in the preceding section, we construct a conservative mapping of the CQP dispatch, derive an episode backward recursion, and establish convergence of mini-batch updates.
	
	\subsection{Conservative Mapping of the Dispatch Policy}
	\label{sec:mpc-differentiability}
	
	\begin{definition}[{\cite[Definition~4]{bolte2021conservative}}]
		Let \(F:\mathcal U\to\mathbb R^m\) be locally Lipschitz on
		\(\mathcal U\subseteq\mathbb R^n\). A set-valued mapping
		\(\mathcal J_F:\mathcal U\rightrightarrows\mathbb R^{m\times n}\) is a
		conservative mapping of \(F\) if it is nonempty-valued, locally
		bounded, has a closed graph in
		\(\mathcal U\times\mathbb R^{m\times n}\), and satisfies
		\[
		\frac{\mathrm d}{\mathrm dr}F(\boldsymbol\gamma(r))
		=J\dot{\boldsymbol\gamma}(r),\qquad
		\forall J\in\mathcal J_F(\boldsymbol\gamma(r)),
		\]
		for almost every \(r\in[0,1]\) along every absolutely continuous path
		\(\boldsymbol\gamma:[0,1]\to\mathcal U\). When \(m=1\),
		\(x\mapsto\{J^\top:J\in\mathcal J_F(x)\}\) is a conservative gradient
		field of \(F\), and any element of it is a conservative gradient at \(x\).
	\end{definition}
	
	Using the matrix form \eqref{eq:cqp-parametric} of the CQP, the
	following result constructs a conservative mapping for the dispatch
	policy and gives a matrix selection based on its active constraints.
	\begin{proposition}[Conservative mapping of the optimal dispatch]
		\label{prop:cqp-policy-sensitivity}
		Fix the prediction horizon \(H_t\), and denote the stacked input
		vector by
		\(\boldsymbol v=(\widehat{\boldsymbol p}_t^{\top},\boldsymbol s_t^{\top})^{\top}\in\mathcal P\).
		The optimal dispatch map
		\(\boldsymbol y^\star:\mathcal P\to\mathbb R^{(6+M)H_t}\)
		is piecewise affine and Lipschitz continuous on \(\mathcal P\).
		
		For any set \(\mathcal B\) of inequality indices in
		\eqref{eq:cqp-parametric}, let \(G_{\mathcal B}\) and
		\(F_{\mathcal B}\) denote the submatrices of \(G\) and \(F\)
		formed by the rows indexed by \(\mathcal B\), and
		\((\boldsymbol b_0)_{\mathcal B}\) the corresponding
		subvector of \(\boldsymbol b_0\), and define
		\begin{equation}
			K_{\mathcal B}:=
			\begin{bmatrix}
				Q&G_{\mathcal B}^{\top}\\
				G_{\mathcal B}&0
			\end{bmatrix}.
			\label{eq:cqp-kkt-matrix}
		\end{equation}
		Let \(\mathfrak B\) be the family of all such index sets
		for which \(K_{\mathcal B}\) is nonsingular.
		For each \(\mathcal B\in\mathfrak B\), define the affine maps
		\(\boldsymbol y_{\mathcal B}\) and \(\boldsymbol\mu_{\mathcal B}\) by
		\begin{equation}
			K_{\mathcal B}
			\begin{bmatrix}
				\boldsymbol y_{\mathcal B}(\boldsymbol v)\\
				\boldsymbol\mu_{\mathcal B}(\boldsymbol v)
			\end{bmatrix}
			=
			\begin{bmatrix}
				-\boldsymbol q_0-C\boldsymbol v\\
				(\boldsymbol b_0)_{\mathcal B}+F_{\mathcal B}\boldsymbol v
			\end{bmatrix}.
			\label{eq:cqp-affine-candidate}
		\end{equation}
		Their respective Jacobians \(M_{\mathcal B}\) and \(N_{\mathcal B}\)
		with respect to \(\boldsymbol v\) satisfy
		\begin{equation}
			K_{\mathcal B}
			\begin{bmatrix}M_{\mathcal B}\\N_{\mathcal B}\end{bmatrix}
			=
			\begin{bmatrix}-C\\F_{\mathcal B}\end{bmatrix}.
			\label{eq:cqp-policy-jacobian}
		\end{equation}
		The set-valued mapping
		\begin{equation}
			\mathcal D_{\mathrm{QP}}(\boldsymbol v)
			:=\operatorname{conv}\bigl\{M_{\mathcal B}\mid
			\mathcal B\in\mathfrak B,\,
			\boldsymbol y_{\mathcal B}(\boldsymbol v)
			=\boldsymbol y^\star(\boldsymbol v)\bigr\}
			\label{eq:cqp-conservative-jacobian}
		\end{equation}
		is a conservative mapping of \(\boldsymbol y^\star\) with respect
		to the load prediction vector and current state.
		
		At any \(\boldsymbol v\in\mathcal P\), let
		\(\mathcal A=\{q\mid (G\boldsymbol y^\star(\boldsymbol v))_q=(\boldsymbol b_0+F\boldsymbol v)_q\}\)
		index the active inequalities. If \(\mathcal B\subseteq\mathcal A\)
		and the rows of \(G_{\mathcal B}\) form a basis of the row space of
		\(G_{\mathcal A}\), then the reduced KKT matrix \(K_{\mathcal B}\)
		is nonsingular and \(M_{\mathcal B}\in\mathcal D_{\mathrm{QP}}(\boldsymbol v)\).
	\end{proposition}
	
	\begin{proof}
		\emph{Nonsingularity of the reduced KKT matrix.}
		Fix \(\boldsymbol v\in\mathcal P\) and choose \(\mathcal B\)
		as in the last part of the proposition.
		Suppose \(G_{\mathcal A}\boldsymbol h=0\) and
		\(\boldsymbol h^\top Q\boldsymbol h=0\).
		By \eqref{eq:cqp-zero-curvature}, \(\boldsymbol h_\xi=0\)
		and \(h_{c_{i,k}}=h_{d_{i,k}}\) for every \(i,k\).
		By charge--discharge complementarity, at least one power in
		each pair is zero. The corresponding active nonnegativity
		constraint forces both perturbations to vanish.
		Hence \(Q\) is positive definite on
		\(\ker G_{\mathcal A}=\ker G_{\mathcal B}\).
		If \(K_{\mathcal B}(\boldsymbol h,\boldsymbol r)=0\), then
		\(Q\boldsymbol h+G_{\mathcal B}^{\top}\boldsymbol r=0\)
		and \(G_{\mathcal B}\boldsymbol h=0\).
		Multiplying the first equality by \(\boldsymbol h^\top\)
		gives \(\boldsymbol h^\top Q\boldsymbol h=0\), so
		\(\boldsymbol h=0\). Since \(G_{\mathcal B}\) has full row rank,
		\(\boldsymbol r=0\). Thus \(\mathcal B\in\mathfrak B\).
		
		\emph{Piecewise affine representation.}
		By the KKT conditions for \eqref{eq:cqp-parametric},
		the negative objective gradient at \(\boldsymbol y^\star(\boldsymbol v)\)
		is a nonnegative linear combination of the rows of \(G_{\mathcal A}\).
		Expressing it in the basis formed by the rows of \(G_{\mathcal B}\)
		and using the corresponding active equalities gives
		\eqref{eq:cqp-affine-candidate}, with coefficients
		\(\boldsymbol\mu_{\mathcal B}(\boldsymbol v)\) that need not be
		nonnegative. Nonsingularity of \(K_{\mathcal B}\) yields
		\(\boldsymbol y_{\mathcal B}(\boldsymbol v)=\boldsymbol y^\star(\boldsymbol v)\).
		Hence \(M_{\mathcal B}\in\mathcal D_{\mathrm{QP}}(\boldsymbol v)\)
		by \eqref{eq:cqp-conservative-jacobian}.
		
		For each active set \(\mathcal A\) that occurs on \(\mathcal P\),
		fix one such \(\mathcal B\). Let \(\mathcal R_{\mathcal A}\)
		consist of all \(\boldsymbol v\in\mathcal P\) for which there
		exists \(\boldsymbol\lambda_{\mathcal A}\ge0\) satisfying
		\begin{equation}
			\begin{aligned}
				G\boldsymbol y_{\mathcal B}(\boldsymbol v)
				&\le\boldsymbol b_0+F\boldsymbol v,\\
				G_{\mathcal A}\boldsymbol y_{\mathcal B}(\boldsymbol v)
				&=(\boldsymbol b_0)_{\mathcal A}+F_{\mathcal A}\boldsymbol v,\\
				Q\boldsymbol y_{\mathcal B}(\boldsymbol v)+\boldsymbol q_0
				&=-G_{\mathcal A}^{\top}\boldsymbol\lambda_{\mathcal A}
				-C\boldsymbol v.
			\end{aligned}
			\label{eq:cqp-critical-region}
		\end{equation}
		The pairs \((\boldsymbol v,\boldsymbol\lambda_{\mathcal A})\)
		satisfying \eqref{eq:cqp-critical-region} with
		\(\boldsymbol v\in\mathcal P\) and \(\boldsymbol\lambda_{\mathcal A}\ge0\)
		form a polyhedron. Its projection \(\mathcal R_{\mathcal A}\)
		onto the \(\boldsymbol v\)-coordinates is therefore a closed
		polyhedron \cite[Prop.~3.55(a)]{rockafellar1998variational}.
		On this region, the KKT conditions and uniqueness imply
		\(\boldsymbol y_{\mathcal B}=\boldsymbol y^\star\).
		Finitely many such regions cover \(\mathcal P\), and the affine
		maps agree on overlaps. Thus \(\boldsymbol y^\star\) is continuous
		and piecewise affine. Since \(\mathcal P\) is convex, each line
		segment in \(\mathcal P\) splits into finitely many affine pieces.
		Hence \(\max_{\mathcal B\in\mathfrak B}\|M_{\mathcal B}\|\)
		is a Lipschitz constant for \(\boldsymbol y^\star\).
		
		\emph{Conservative chain rule.} Differentiating
		\eqref{eq:cqp-affine-candidate} gives \eqref{eq:cqp-policy-jacobian}.
		Because \(\boldsymbol y^\star\) is a continuous selection from the
		finite family of affine maps
		\(\{\boldsymbol y_{\mathcal B}\}_{\mathcal B\in\mathfrak B}\), the
		convex hull \(\mathcal D_{\mathrm{QP}}\) in
		\eqref{eq:cqp-conservative-jacobian} has nonempty values (by the
		basis construction), is uniformly bounded, and has a closed graph by
		continuity and finiteness of \(\mathfrak B\); along any absolutely
		continuous path \(\boldsymbol\gamma:[0,1]\to\mathcal P\), the
		derivative of \(\boldsymbol y^\star\circ\boldsymbol\gamma\) equals
		\(M_{\mathcal B}\dot{\boldsymbol\gamma}\) almost everywhere on
		\(\{r:\boldsymbol y^\star(\boldsymbol\gamma(r))=\boldsymbol y_{\mathcal B}(\boldsymbol\gamma(r))\}\)
		\cite[Sec.~3.4]{bolte2022automatic}. Hence
		\(\mathcal D_{\mathrm{QP}}\) is a conservative mapping of
		\(\boldsymbol y^\star\).
	\end{proof}
	
	Proposition~\ref{prop:cqp-policy-sensitivity} yields a computable primal
	selection from \(\mathcal D_{\mathrm{QP}}\) at every
	\(\boldsymbol v\in\mathcal P\) with \(Q\succeq0\) and without LICQ,
	unlike the strongly convex, LICQ-dependent dual formulation
	in~\cite{zuliani2025bpmpc}. Numerically, active inequalities are
	identified within solver feasibility tolerances and a full-row-rank
	basis \(\mathcal B\) is extracted from \(G_{\mathcal A}\) before solving
	\eqref{eq:cqp-policy-jacobian}.
	
	\subsection{Backward Propagation Through the Closed Loop}
	\label{sec:dfl-temporal-credit}
	We now compute a conservative gradient of an episode loss
	\(\mathcal J(\theta)\) (omitting the episode superscript). For \(t\in\{0,\ldots,T-1\}\), write
	\(F_t(\theta,\boldsymbol s):=f_\theta^{H_t}(\hist_t,\boldsymbol s,\tau_t)\),
	assume \(F_t\) is locally Lipschitz with conservative mapping
	\(\mathcal D_{f,t}\), and pick
	\(\bigl[J_{\theta,t}^{f}\ J_{s,t}^{f}\bigr]\in\mathcal D_{f,t}(\theta,\boldsymbol s_t)\)
	along the forward rollout.
	
	To organize the backward recursion, let \(\mathcal J_t(\boldsymbol s_t,\theta)\)
	denote the remaining episode loss from interval \(t\) onward:
	\[
	\begin{aligned}
		\mathcal J_t(\boldsymbol s_t,\theta)
		&=\mathcal C(\boldsymbol s_t,\boldsymbol w_t,p_t)
		+\mathcal J_{t+1}(\boldsymbol s_{t+1},\theta),\\
		\mathcal J_T(\boldsymbol s_T,\theta)
		&=\Psi(\mathbf E_T,\mathbf E_{\mathrm{tar}}),
	\end{aligned}
	\]
	so that \(\mathcal J(\theta)=\mathcal J_0(\boldsymbol s_0,\theta)\).
	Let
	\((\boldsymbol g_t,\overline{\boldsymbol s}_t)\) denote a conservative
	gradient of \(\mathcal J_t\) with respect to
	\((\theta,\boldsymbol s_t)\), initialized at \(t=T\) by
	\(\boldsymbol g_T=\boldsymbol 0\) and
	\(\overline{\boldsymbol s}_T=\bigl[\nabla_{\mathbf E}\Psi(\mathbf E_T,\mathbf E_{\mathrm{tar}})^\top,\ \boldsymbol 0^\top\bigr]^\top\), where the zero entries correspond to the non-energy components of
	\(\boldsymbol s_T\).
	
	For \(t=T-1,\ldots,0\), holding \(\boldsymbol s_t\) fixed, \(\theta\) enters \(\mathcal J_t\) through \(\mathcal J_{t+1}\) and \(\widehat{\boldsymbol p}_t=F_t(\theta,\boldsymbol s_t)\), whereas \(\boldsymbol s_t\) enters through \(\mathcal C_t=\mathcal C(\boldsymbol s_t,\boldsymbol w_t,p_t)\), \(\Phi(\boldsymbol s_t,\boldsymbol w_t,p_t)\), the CQP input, and \(F_t\). The conservative chain rule gives
	\begin{equation}
		\begin{aligned}
			\boldsymbol g_t
			&=\boldsymbol g_{t+1}
			+(J_{\theta,t}^{f})^\top
			\overline{\boldsymbol p}_t,\\
			\overline{\boldsymbol s}_t
			&=\nabla_{\boldsymbol s}\mathcal C_t
			+\left(
			\frac{\partial\Phi}{\partial\boldsymbol s}
			\right)^{\!\top}
			\overline{\boldsymbol s}_{t+1}
			+\overline{\boldsymbol s}_t^{\mathrm{QP}}
			+(J_{s,t}^{f})^\top
			\overline{\boldsymbol p}_t,
		\end{aligned}
		\label{eq:dfl-back-predictor}
	\end{equation}
	where \(\overline{\boldsymbol p}_t\) is the sensitivity of \(\mathcal J_t\)
	with respect to \(\widehat{\boldsymbol p}_t\), and
	\(\overline{\boldsymbol s}_t^{\mathrm{QP}}\) is the sensitivity
	of \(\boldsymbol s_t\) through the CQP. Because
	\(r^{\max},\bar z_m\ge0\), the \([\cdot]_+^2\) penalty terms in
	\eqref{eq:dfl-realized-cost} make \(\mathcal C\) continuously
	differentiable in \((\boldsymbol s_t,\boldsymbol w_t)\), while \(\Phi\)
	in \eqref{eq:dfl-realized-dynamics} is affine.
	
	To compute them from \(\overline{\boldsymbol s}_{t+1}\),
	first propagate through \(\mathcal C_t\) and \(\Phi\) to
	\(\boldsymbol w_t\):
	\begin{equation}
		\overline{\boldsymbol w}_t
		=
		\nabla_{\boldsymbol w}\mathcal C_t
		+
		\left(
		\frac{\partial\Phi}{\partial\boldsymbol w}
		\right)^{\!\top}
		\overline{\boldsymbol s}_{t+1}.
		\label{eq:dfl-back-execution}
	\end{equation}
	Next, \(\boldsymbol w_t=\mathcal R(P_0\boldsymbol y^\star(\widehat{\boldsymbol p}_t,\boldsymbol s_t),p_t)\).
	On \(\boldsymbol w_t^{\mathrm{ref}}\in\mathbb R_+^4\),
	\(\mathcal R(\cdot,p_t)\) in \eqref{eq:dfl-execution-guard} is
	continuous with two smooth branches (\(\gamma_t=1\) and \(\gamma_t<1\))
	of bounded Jacobian, so the convex hull of its limiting branch Jacobians
	forms a conservative mapping
	\(\mathcal D_{\mathcal R}(\boldsymbol w_t^{\mathrm{ref}},p_t)\); we take
	\(R_t=I\) when \(\gamma_t=1\) and the discharge-scaling branch Jacobian
	when \(\gamma_t<1\), so
	\(R_t\in\mathcal D_{\mathcal R}(\boldsymbol w_t^{\mathrm{ref}},p_t)\).
	Letting \(\mathcal B_t\) index an active row-space basis of the CQP at
	interval \(t\) (horizon \(H_t\)), Proposition~\ref{prop:cqp-policy-sensitivity}
	and \eqref{eq:cqp-policy-jacobian} give
	\((\overline{\boldsymbol p}_t^{\top},(\overline{\boldsymbol s}_t^{\mathrm{QP}})^{\top})^{\top}=M_{\mathcal B_t}^{\top}P_0^{\top}R_t^{\top}\overline{\boldsymbol w}_t\),
	evaluated via one linear solve:
	\begin{equation}
		\begin{bmatrix}
			\overline{\boldsymbol p}_t\\
			\overline{\boldsymbol s}_t^{\mathrm{QP}}
		\end{bmatrix}
		=
		\begin{bmatrix}
			-C\\F_{\mathcal B_t}
		\end{bmatrix}^{\!\top}
		K_{\mathcal B_t}^{-\top}
		\begin{bmatrix}
			P_0^\top R_t^\top\overline{\boldsymbol w}_t\\
			\boldsymbol 0
		\end{bmatrix}.
		\label{eq:dfl-qp-backward}
	\end{equation}
	Running \eqref{eq:dfl-back-execution}, \eqref{eq:dfl-qp-backward}, and
	\eqref{eq:dfl-back-predictor} from \(t=T-1\) to \(0\) yields
	\(\boldsymbol g_0\). Because \(\boldsymbol s_0\) is independent of
	\(\theta\), Proposition~\ref{prop:cqp-policy-sensitivity} and the
	conservative chain rule~\cite{bolte2021conservative} ensure that
	\(\boldsymbol g_0\) is a conservative gradient of
	\(\mathcal J(\theta)\) with respect to \(\theta\).
	
	\subsection{Training Algorithm and Convergence}
	\label{sec:dfl-training-algorithm}
	Let \(m=|\mathcal D_{\mathrm{train}}|\) be the number of training
	episodes and choose a mini-batch size \(b\in\{1,\ldots,m\}\). Starting
	from an initial parameter vector \(\theta^{(0)}\), at iteration \(n\)
	we sample a mini-batch
	\(\mathcal S_n\subseteq\mathcal D_{\mathrm{train}}\) uniformly from all
	subsets of size \(b\), independently of previous iterations. For each
	episode \(j\in\mathcal S_n\), we simulate the closed-loop rollout under
	\(\theta^{(n)}\) and run the backward recursion
	\eqref{eq:dfl-back-predictor}--\eqref{eq:dfl-qp-backward} to obtain
	a conservative gradient \(\boldsymbol g_0^{(j)}(\theta^{(n)})\). The
	parameters are then updated by
	\begin{equation}
		\theta^{(n+1)}
		=
		\theta^{(n)}
		-
		\eta_n
		\sum_{j\in\mathcal S_n}
		\frac{m\omega_j}{b}
		\boldsymbol g_0^{(j)}(\theta^{(n)}),
		\qquad \eta_n>0.
		\label{eq:dfl-parameter-update}
	\end{equation}
	Because each training episode is included in \(\mathcal S_n\) with
	probability \(b/m\), the scaling factor \(m/b\) ensures that the
	expected update direction equals the full-data weighted conservative
	gradient
	\(\sum_{j\in\mathcal D_{\mathrm{train}}}\omega_j\boldsymbol g_0^{(j)}(\theta^{(n)})\).
	In particular, when \(\omega_j=1/m\), we have \(m\omega_j/b=1/b\), so
	\eqref{eq:dfl-parameter-update} reduces to the usual mini-batch average
	of the episode conservative gradients.
	Algorithm~\ref{alg:closed-loop-training} summarizes this procedure.
	The following convergence result follows directly from
	\cite[Theorem~9]{bolte2021conservative}.
	\begin{algorithm}[!t]
		\caption{Closed-loop mini-batch training}
		\label{alg:closed-loop-training}
		\begin{algorithmic}[1]
			\Require Training episodes, weights \(\omega_j\), initial states \(\bar{\boldsymbol s}_0^{(j)}\), initial parameters \(\theta^{(0)}\), mini-batch size \(b\), number of updates \(N\), and step sizes \(\eta_0,\ldots,\eta_{N-1}\).
			\For{\(n=0,\ldots,N-1\)}
			\State Sample a uniform mini-batch \(\mathcal S_n\) of \(b\) episodes.
			\For{each episode \(j\in\mathcal S_n\)}
			\State Simulate episode \(j\) under \(\theta^{(n)}\); store states and \(\mathcal B_t\).
			\State Set \(\overline{\boldsymbol s}_T^{(j)}\) from \(\Psi\) and \(\boldsymbol g_T^{(j)}=\boldsymbol 0\).
			\State Run \eqref{eq:dfl-back-predictor}--\eqref{eq:dfl-qp-backward} for \(t=T-1,\ldots,0\).
			\EndFor
			\State Update \(\theta^{(n+1)}\) using \eqref{eq:dfl-parameter-update}.
			\EndFor
			\State \Return \(\theta^{(N)}\).
		\end{algorithmic}
	\end{algorithm}
	
	\begin{proposition}[Convergence of mini-batch updates]
		\label{prop:closed-loop-convergence}
		Let the predictor be a finite feedforward network built
		from affine layers and elementwise activations chosen
		from the identity, sigmoid, tanh, softplus, GELU,
		ReLU, leaky ReLU with a fixed positive slope parameter,
		and continuous piecewise-polynomial functions with
		finitely many pieces, using a derivative from the convex
		hull of limiting one-sided derivatives at each activation
		breakpoint. Assume that the iterates \(\theta^{(n)}\)
		almost surely remain in a fixed compact subset of the open
		admissible parameter domain, and that the step sizes satisfy
		\[
		\sum_{n=0}^{\infty}\eta_n=\infty,
		\qquad
		\eta_n\log(n+2)\longrightarrow0.
		\]
		Let \(\mathcal D_{\mathcal L}\) be the convex-valued conservative
		gradient field of \(\mathcal L\) induced by
		\eqref{eq:dfl-back-predictor}--\eqref{eq:dfl-qp-backward} from
		\(\mathcal D_{f,t}\), \(\mathcal D_{\mathrm{QP}}\), and
		\(\mathcal D_{\mathcal R}\). Then, almost surely,
		\(\mathcal L(\theta^{(n)})\) converges, and every
		accumulation point \(\bar\theta\) of the iterates
		generated by \eqref{eq:dfl-parameter-update} satisfies
		\(0\in\mathcal D_{\mathcal L}(\bar\theta)\).
	\end{proposition}
	
	\section{Simulation Study}
	\subsection{Experimental Setup}
	\label{sec:simulation-setup}
	\emph{Computing environment.}
	Simulations run on an Ubuntu 20.04.6 LTS server (two Intel Xeon Gold 5218R CPUs, two NVIDIA H100 and two A100 PCIe GPUs) using Python 3.10, PyTorch 2.5.1 (CUDA 12.1), and Gurobi 13.0.3 on the CPU for MPC subproblems. Code is available at \url{https://github.com/qichaosustech/DFL-MPC}.
	
	\emph{Data.}
	In this work, we use the MIT Supercloud dataset~\cite{samsi2021supercloud}.
	We collect 100 single-node BERT jobs for training, 20 for validation,
	and 20 for testing. For each job, we use the sum of the simultaneous power readings
	from its two GPUs as a proxy for the data center load.
	Table~\ref{tab:sim-cqp} lists the dispatch parameters and cost weights.
	
	\begin{table}[!htb]
		\caption{Dispatch parameters and cost weights.}
		\label{tab:sim-cqp}
		\centering\footnotesize
		\setlength{\tabcolsep}{2pt}
		\begin{tabular*}{\columnwidth}{@{\extracolsep{\fill}}lrr@{}}
			\toprule
			Storage parameter & Battery & Supercapacitor \\
			\midrule
			Energy capacity (Wh) & 40.00 & 0.30 \\
			Charge and discharge power limits (W) & 40.00 & 20.00 \\
			Charge and discharge efficiencies & 0.97 & 0.98 \\
			Initial and target SOC (\%) & 50.00 & 50.00 \\
			SOC bounds (\%) & 10.00--90.00 & 10.00--90.00 \\
			Throughput weight \(\alpha_i\) & 0.20 & 0.05 \\
			Device ramp weight \(\beta_i\) & 0.02 & \(2.00\times 10^{-3}\) \\
			\midrule
			MPC, grid, and service parameters & \multicolumn{2}{r@{}}{Value} \\
			\midrule
			Control interval / max horizon & \multicolumn{2}{r@{}}{1.00~s / 20 steps} \\
			Grid import lower bound (hard) & \multicolumn{2}{r@{}}{0.00~W} \\
			Grid import budget \(B\) (soft) & \multicolumn{2}{r@{}}{\(\max\{200.00~\mathrm{W},Q_{0.95},1.10\bar p\}\)} \\
			Grid ramp-rate limit \(r^{\max}\) & \multicolumn{2}{r@{}}{1.00~W/s} \\
			Filter center frequency / damping ratio & \multicolumn{2}{r@{}}{0.10~Hz / 0.10} \\
			Filter-output threshold \(\bar z_1\) & \multicolumn{2}{r@{}}{0.00~W} \\
			Grid cost weights \((w_p,w_r,w_1)\) & \multicolumn{2}{r@{}}{\((1.00,0.30,50.00)\)} \\
			Terminal weights \((\lambda_f,\lambda_{\mathrm{end}})\) & \multicolumn{2}{r@{}}{\((0.10,0.10)\)} \\
			\bottomrule
		\end{tabular*}
		\par\smallskip
		\parbox{\columnwidth}{\footnotesize
			\(Q_{0.95}\) and \(\bar p\) are the 95th percentile and mean of the preceding 120 1-s loads at service start; \(B\) stays fixed during service.}
	\end{table}
	
	\emph{Units.}
	Power, energy, and accumulated cost are reported in W, Wh,
	and cost units (CU), respectively. The 1-s interval is converted to hours
	for energy and cost accumulation; ramp rates and filter
	dynamics use seconds.
	The parameters in Table~\ref{tab:sim-cqp} satisfy the assumptions of
	Propositions~\ref{prop:optimal-exclusivity}--\ref{prop:cqp-policy-sensitivity}
	and Theorem~\ref{cor:optimal-values} throughout the simulations.
	
	\emph{Training and comparisons.}
	Every second, the predictor maps the preceding 120~s of load
	measurements (sampled every 100~ms) to the mean load over each of the
	next 20 one-second intervals. The DFL predictor encodes 10 storage,
	grid, and service-time inputs via a \(10\!\to\!32\!\to\!16\) tanh
	multilayer perceptron (MLP), concatenates this embedding with 405
	load-history features, and passes them to a prediction head with 64 GELU
	hidden units and 20 softplus outputs. Two baselines minimize load
	prediction MSE: the history-only MSE baseline applies the same head to
	the 405 load-history features alone, whereas the state-aware MSE
	predictor shares the DFL architecture and uses pre-dispatch states from
	MIQP replays on the training jobs (with measured future loads as
	predictions).
	
	To avoid backpropagating through a full service, we initialize DFL from
	the history-only MSE baseline and train all parameters under CQP
	dispatch over closed-loop rollouts of length \(K\) (\(K=60\)~s in the
	main experiment, with 1-s replanning, a 20-s horizon, and one terminal
	energy penalty after \(K\)~s). We train across three seeds using Adam
	(learning rate \(3\times 10^{-4}\), mini-batch size 16, up to 1,000
	updates). Every 100 updates, we run 300-s closed-loop CQP replays from
		four starting times on each of the 20 validation jobs (counting only
		service operating costs and one terminal energy penalty). We average
		over the four starts per job, then over jobs sharing each compute node,
		and stop when the mean across nodes and seeds first fails to decrease,
		retaining the preceding checkpoint for all three seeds (update 200 in
		the main experiment). Unless otherwise
	stated, each predictor is held fixed during testing and evaluated with
	Gurobi solving the 20-step MIQP~\eqref{prob:miqp} every second
	(shortening the horizon as the service ends) under the no-export
	execution map~\eqref{eq:dfl-execution-guard}.
	
	\subsection{Load Prediction Accuracy and Dispatch Performance}
	\label{sec:test-comparison}
	We compare five load predictors using prediction MSE and realized dispatch cost under this MIQP controller, with a measured-load oracle (supplying the measured load over the current prediction horizon) as a reference. The \emph{5-s trailing mean} and \emph{60-s trailing mean} average the measured load over the last 5 and 60 completed seconds, respectively.
	
	We compute the load prediction MSE by averaging squared differences between
	predicted and measured load over 20 prediction steps and replanning
	times in each service. With HESS, realized cost includes the operating costs and one
	service-end energy penalty. Without HESS, grid import equals the
	measured load (\(g_t=p_t\)), so only the budget, ramp, and filter
	penalties apply. All methods share the same service windows, budgets,
	pre-service grid import, and initial filter states.
	
	For the 300-s and 600-s services, each of the 20 test
	jobs has equal weight after averaging its replay starts and applicable
	training seeds. Among the five predictors in
	Table~\ref{tab:test-forecast-dispatch}, state-aware MSE yields the lowest
	prediction MSE at both durations. Closed-loop DFL yields the lowest
	mean dispatch cost, saving 7.38\% at 300~s and 8.25\% at 600~s relative to
	the history-only MSE baseline. The corresponding savings relative to
	the state-aware MSE predictor are 7.25\% and 8.14\%. Across individual test jobs, closed-loop DFL outperforms the
	history-only MSE baseline on 19 of 20 jobs at 300~s and all 20 jobs
	at 600~s (median paired reductions of 1.74 and 4.25~CU).
	
	\begin{table}[!htbp]
		\caption{Load prediction MSE and realized cost with and without HESS.}
		\label{tab:test-forecast-dispatch}
		\centering\footnotesize
		\setlength{\tabcolsep}{3pt}
		\begin{tabular*}{\columnwidth}{@{\extracolsep{\fill}}lrr@{}}
			\toprule
			Method & MSE (W\(^2\)) & Cost (CU) \\
			\midrule
			\multicolumn{3}{@{}l}{\emph{300-s service}} \\
			Without HESS & --- & \meanSD{164.28}{118.91}{2.7em} \\
			MSE baseline & \meanSD{851.62}{1099.29}{3.2em} & \meanSD{61.66}{48.92}{2.7em} \\
			State-aware MSE & \meanSD{\mathbf{838.42}}{1044.56}{3.2em} & \meanSD{61.57}{48.49}{2.7em} \\
			Closed-loop DFL (60 s) & \meanSD{917.24}{1250.02}{3.2em} & \meanSD{\mathbf{57.11}}{40.37}{2.7em} \\
			5-s trailing mean & \meanSD{1024.52}{1429.80}{3.2em} & \meanSD{86.77}{38.96}{2.7em} \\
			60-s trailing mean & \meanSD{1014.83}{1591.06}{3.2em} & \meanSD{86.21}{59.59}{2.7em} \\
			Measured load (oracle) & \meanSD{0.00}{0.00}{3.2em} & \meanSD{2.64}{4.21}{2.7em} \\
			\midrule
			\multicolumn{3}{@{}l}{\emph{600-s service}} \\
			Without HESS & --- & \meanSD{340.26}{198.15}{2.7em} \\
			MSE baseline & \meanSD{878.27}{974.33}{3.2em} & \meanSD{123.36}{76.84}{2.7em} \\
			State-aware MSE & \meanSD{\mathbf{866.28}}{932.20}{3.2em} & \meanSD{123.21}{76.41}{2.7em} \\
			Closed-loop DFL (60 s) & \meanSD{957.54}{1167.11}{3.2em} & \meanSD{\mathbf{113.18}}{62.05}{2.7em} \\
			5-s trailing mean & \meanSD{1002.76}{940.33}{3.2em} & \meanSD{181.24}{73.25}{2.7em} \\
			60-s trailing mean & \meanSD{1055.21}{1402.17}{3.2em} & \meanSD{177.98}{94.89}{2.7em} \\
			Measured load (oracle) & \meanSD{0.00}{0.00}{3.2em} & \meanSD{4.78}{7.44}{2.7em} \\
			\midrule
			\multicolumn{3}{@{}l}{\emph{10,000-s service}} \\
			Without HESS & --- & 15842.31 \\
			MSE baseline & \textbf{1208.14} & 4276.69 \\
			State-aware MSE & 1211.42 & 4345.73 \\
			Closed-loop DFL (60 s) & 1222.68 & \textbf{3945.14} \\
			5-s trailing mean & 1493.57 & 5445.46 \\
			60-s trailing mean & 1242.19 & 5474.17 \\
			Measured load (oracle) & 0.00 & 76.70 \\
			\bottomrule
		\end{tabular*}
		\par\smallskip
		\parbox{\columnwidth}{\footnotesize
			The 300-s and 600-s entries are means \(\pm\) sample
			standard deviations (SDs) across the 20 test jobs.}
	\end{table}
	
	To evaluate closed-loop performance over a longer service period, we
	also replay a 10,000-s window of test job \texttt{77086644288819},
	starting 120~s into its recording. On this extended service, closed-loop
	DFL reduces realized dispatch cost by 7.75\% relative to the
	history-only MSE baseline (from 4276.69 to 3945.14~CU) and by 9.22\%
	relative to the state-aware MSE predictor. In this window, the
	cost without HESS is 15,842.31~CU, so DFL with HESS saves 75.10\%.
	
	\subsection{Power Trajectories and Cost Components}
	\label{sec:power-trajectories}
\begin{figure}[!htbp]
		\centering
		\includegraphics[width=\columnwidth]{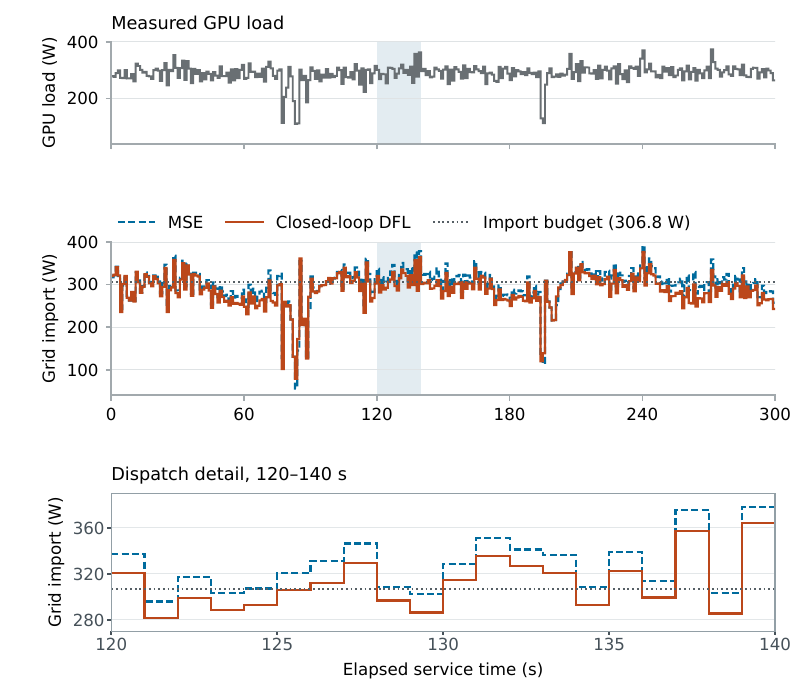}
		\caption{Measured GPU load and grid import (1-s averages) during a 300-s replay
			of job \texttt{3054925459831} under the same MIQP controller; the bottom
			panel enlarges the shaded 120--140~s interval.} 
		\label{fig:forecast-dispatch-trace}
	\end{figure}

\begin{figure}[!htbp]
		\centering
		\includegraphics[width=\columnwidth]{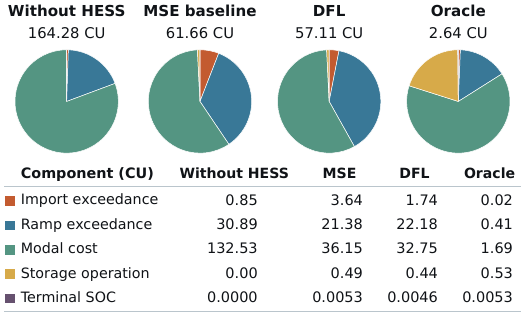}
		\caption{Mean 300-s cost across the 20  test jobs.
		}
		\label{fig:trace-cost-shares}
		\vspace{-1em}
	\end{figure}

	To examine how closed-loop DFL reduces realized dispatch cost,
	Figs.~\ref{fig:forecast-dispatch-trace} and~\ref{fig:trace-cost-shares}
	compare power trajectories and mean 300-s cost components under the same
	MIQP controller. In Fig.~\ref{fig:forecast-dispatch-trace}, grid import
	exceeds the budget for 63~s without HESS (276.44~CU), 140~s with MSE
	(155.15~CU), and 86~s with DFL (130.73~CU); DFL saves 15.74\% over MSE
	while spending 23~s longer above budget than the load alone. Across all
	20 test jobs (Fig.~\ref{fig:trace-cost-shares}), HESS sharply lowers the
	dominant 0.1-Hz modal cost and overall cost, though import-exceedance
	cost remains higher than without HESS; relative to MSE, DFL further cuts
	both modal and import-exceedance costs with only a modest rise in grid
	ramp cost. Overall, these results demonstrate the substantial cost
	benefits of HESS while highlighting a trade-off from its additional
	charging requirements, and indicate that DFL enables more cost-effective
	HESS operation than MSE.
	\subsection{Ablation Studies of Closed-Loop Rollout Training}
	\label{sec:training-ablations}
	\subsubsection{Training rollout length}
	\label{sec:training-length}
	We vary the training rollout length \(K\) while keeping the nominal
	service duration at \(T=300\)~s (so the predictor receives \(T-t\)).
	Each training CQP plans 20 steps, even for \(K=1\)~s, and \(\Psi\) is
	applied once at the end of the \(K\)-second rollout. Validation and
	testing use \(H_t=\min\{20,T-t\}\) with their respective service
	durations.
	
	In Table~\ref{tab:training-length}, the one-step rollout (\(K=1\)~s)
	increases mean cost by over 56\% relative to MSE because its loss omits
	how the first action affects subsequent filter penalties. Increasing
		\(K\) from 60 to 200~s raises savings by 1.27 and 1.62 percentage
		points for 300-s and 600-s services, respectively, as time per update
		rises from 3.73 to 13.59~s. At \(K=300\)~s, savings reach 8.88\%
		and 10.35\% at 19.04~s per update. Only this rollout reaches the last 19~s, where training and evaluation
	use different planning horizons.
	
	\begin{table}[!htbp]
		\caption{Mean time per optimizer update and MIQP test cost by closed-loop rollout length.}
		\label{tab:training-length}
		\centering\footnotesize
		\setlength{\tabcolsep}{1pt}
		\begin{tabular*}{\columnwidth}{@{\extracolsep{\fill}}lrrrrr@{}}
			\toprule
			& Time per & \multicolumn{2}{c}{300-s service} & \multicolumn{2}{c@{}}{600-s service} \\
			\cmidrule(lr){3-4}\cmidrule(l){5-6}
			\(K\) (s) & update (s) & Cost (CU) & Save (\%) & Cost (CU) & Save (\%) \\
			\midrule
			MSE & --- & \meanSD{61.66}{48.92}{2.7em} & \(0.00\) & \meanSD{123.36}{76.84}{2.7em} & \(0.00\) \\
			\midrule
			1 & 0.08 & \meanSD{96.63}{62.53}{2.7em} & \(-56.71\) & \meanSD{196.66}{105.22}{2.7em} & \(-59.42\) \\
			20 & 1.27 & \meanSD{58.53}{42.57}{2.7em} & \(5.07\) & \meanSD{117.67}{69.23}{2.7em} & \(4.61\) \\
			40 & 2.56 & \meanSD{57.61}{41.16}{2.7em} & \(6.57\) & \meanSD{114.76}{64.51}{2.7em} & \(6.97\) \\
			60 & 3.73 & \meanSD{57.11}{40.37}{2.7em} & \(7.38\) & \meanSD{113.18}{62.05}{2.7em} & \(8.25\) \\
			80 & 5.52 & \meanSD{57.09}{41.25}{2.7em} & \(7.42\) & \meanSD{112.45}{61.51}{2.7em} & \(8.84\) \\
			100 & 6.73 & \meanSD{57.14}{41.80}{2.7em} & \(7.34\) & \meanSD{112.34}{62.23}{2.7em} & \(8.93\) \\
			200 & 13.59 & \meanSD{56.33}{40.00}{2.7em} & \(8.65\) & \meanSD{111.19}{61.22}{2.7em} & \(9.87\) \\
			300 & 19.04 & \meanSD{56.19}{39.83}{2.7em} & \(8.88\) & \meanSD{110.59}{60.64}{2.7em} & \(10.35\) \\
			\bottomrule
		\end{tabular*}
		\par\smallskip
		\parbox{\columnwidth}{\footnotesize
			Means \(\pm\) SD across 20 jobs; savings are relative to
			history-only MSE.
		}
	\end{table}
	
	\subsubsection{Replanning interval during training}
	\label{sec:training-replan-interval}
	To test whether frequent replanning should be represented during
	training, we fix \(K=60\)~s and a 20-s horizon, and take the first
	\(r\in\{1,5,10,20\}\) one-second intervals of reference powers from each
	CQP solution (\(r=1\)~s in the main experiment), while keeping 1-s
	execution via~\eqref{eq:dfl-execution-guard}, state updates, and loss
	evaluation unchanged.
	
	As shown in Table~\ref{tab:training-replan-interval}, 1-s replanning during training yields
		the lowest mean cost, saving 6.55\% at 300~s and 5.67\% at
		600~s relative to 5-s replanning.
	
	\begin{table}[!htbp]
		\vspace{-0.5em}
		\centering\footnotesize
		\caption{Test cost by training replanning interval.}
		\label{tab:training-replan-interval}
		\setlength{\tabcolsep}{1.5pt}
		\begin{tabular*}{\columnwidth}{@{\extracolsep{\fill}}lrrrrr@{}}
			\toprule
			& & \multicolumn{2}{c}{300-s service} & \multicolumn{2}{c}{600-s service} \\
			\cmidrule(lr){3-4}\cmidrule(l){5-6}
			Interval & Plans & Cost (CU) & Save (\%) & Cost (CU) & Save (\%) \\
			\midrule
			MSE & --- & \meanSD{61.66}{48.92}{2.7em} & \(0.00\) & \meanSD{123.36}{76.84}{2.7em} & \(0.00\) \\
			1~s & 60 & \meanSD{57.11}{40.37}{2.7em} & \(7.38\) & \meanSD{113.18}{62.05}{2.7em} & \(8.25\) \\
			5~s & 12 & \meanSD{61.11}{47.71}{2.7em} & \(0.89\) & \meanSD{119.98}{70.44}{2.7em} & \(2.74\) \\
			10~s & 6 & \meanSD{60.48}{44.62}{2.7em} & \(1.91\) & \meanSD{120.99}{71.40}{2.7em} & \(1.92\) \\
			20~s & 3 & \meanSD{60.62}{44.67}{2.7em} & \(1.69\) & \meanSD{121.16}{71.28}{2.7em} & \(1.79\) \\
			\bottomrule
		\end{tabular*}
		\vspace{-1.5em}
	\end{table}
	
	\subsection{CQP Accuracy and Solve Time}
	\label{sec:cqp-benchmark}
	To evaluate the approximation accuracy and computational efficiency of
	CQP~\eqref{prob:cqp} relative to MIQP~\eqref{prob:miqp}, we solve both
	under identical states and load predictions on 720 matched 20-step
	instances from the 300-s and 600-s test services, sampling the start,
	midpoint, and last full-horizon interval of each job's earliest replay
	window for MSE and DFL (three seeds each).
	
	\begin{table}[!htbp]
		\caption{CQP and MIQP solve time and optimal-value gap.}
		\label{tab:cqp-planning-benchmark}
		\centering\footnotesize
		\begin{tabular*}{\columnwidth}{@{\extracolsep{\fill}}lrrr@{}}
			\toprule
			Solve time (ms) & Median & 95th pct. & Maximum \\
			\midrule
			CQP & 7.29 & 10.67 & 15.81 \\
			MIQP & 13.48 & 17.53 & 138.35 \\
			\midrule
			\multicolumn{3}{@{}l}{CQP--MIQP optimal-value comparison} & Value \\
			\midrule
			\multicolumn{3}{@{}l}{Instances with gap \(\le 10^{-6}\)~CU} & 714/720 \\
			\multicolumn{3}{@{}l}{Maximum observed gap \(J^{\star}_{\mathrm{CQP}}-J^{\star}_{\mathrm{MIQP}}\) (CU)} & \(2.92\times 10^{-3}\) \\
			\multicolumn{3}{@{}l}{Maximum upper bound \(J^{\star}_{\mathrm{CQP}}-J^{\star}_{\triangle}\) (CU)} & \(9.60\times 10^{-3}\) \\
			\bottomrule
		\end{tabular*}
	\end{table}
	
	In Table~\ref{tab:cqp-planning-benchmark}, the CQP matches the MIQP
	optimal value within \(10^{-6}\)~CU on 99.17\% of instances, with a
	small maximum gap bounded via Theorem~\ref{cor:optimal-values}. On one
	CPU thread (including setup, optimization, and feasibility checks),
	both solvers finish well within the 1-s
	interval, while the CQP reduces median and maximum solve times by
	45.92\% and 88.57\%. Thus, the CQP provides a tight, fast
	surrogate for closed-loop training while the MIQP remains feasible for
	1-s online dispatch.
	
	\section{Conclusion}
	\label{sec:conclusion}
This paper presented a closed-loop DFL framework for training
state-aware load predictors in HESS MPC for AI data centers. We
replaced the MIQP MPC problem with a CQP using a
convex-hull relaxation of the binary charge--discharge restriction
and an auxiliary energy upper bound. Under sufficient cost-weight
conditions, the CQP has a unique optimal point satisfying
charge--discharge complementarity, and its optimal-value gap to the
original MIQP is bounded using two CQPs. We formulated predictor
training as a closed-loop bilevel optimization problem and
developed a mini-batch conservative-gradient algorithm via a
reduced KKT system, with convergence guarantees under diminishing
step sizes. On held-out MIT Supercloud GPU traces
under the same MIQP MPC, DFL achieves a significant reduction in the mean realized dispatch
cost relative to the history-only MSE baseline.
	
	\FloatBarrier
	\bibliographystyle{IEEEtran}
	\bibliography{references}

\begin{thebibliography}{10}
\providecommand{\url}[1]{#1}
\csname url@samestyle\endcsname
\providecommand{\newblock}{\relax}
\providecommand{\bibinfo}[2]{#2}
\providecommand{\BIBentrySTDinterwordspacing}{\spaceskip=0pt\relax}
\providecommand{\BIBentryALTinterwordstretchfactor}{4}
\providecommand{\BIBentryALTinterwordspacing}{\spaceskip=\fontdimen2\font plus
\BIBentryALTinterwordstretchfactor\fontdimen3\font minus
  \fontdimen4\font\relax}
\providecommand{\BIBforeignlanguage}[2]{{%
\expandafter\ifx\csname l@#1\endcsname\relax
\typeout{** WARNING: IEEEtran.bst: No hyphenation pattern has been}%
\typeout{** loaded for the language `#1'. Using the pattern for}%
\typeout{** the default language instead.}%
\else
\language=\csname l@#1\endcsname
\fi
#2}}
\providecommand{\BIBdecl}{\relax}
\BIBdecl

\bibitem{shehabi20242024}
A.~Shehabi \emph{et~al.}, ``2024 {United States} data center energy usage
  report,'' Lawrence Berkeley National Laboratory, Berkeley, CA, USA, Tech.
  Rep. LBNL-2001637, Dec. 2024.

\bibitem{choukse2025power}
E.~Choukse \emph{et~al.}, ``Power stabilization for {AI} training
  datacenters,'' 2025, arXiv:2508.14318.

\bibitem{force2025characteristics}
{Large Loads Task Force}, ``Characteristics and risks of emerging large
  loads,'' North American Electric Reliability Corporation, White Paper, Jul.
  2025.

\bibitem{nerc2026risk}
{Large Loads Working Group}, ``Risk mitigation for emerging large loads,''
  North American Electric Reliability Corporation, Reliability Guideline, May
  2026.

\bibitem{rahman2026energy}
S.~Rahman and T.~A. Khan, ``Energy storage systems for {AI} data centers: A
  review of technologies, characteristics, and applicability,''
  \emph{Energies}, vol.~19, no.~3, 2026, {Art.~no.}~634.

\bibitem{torell2026principles}
W.~Torell, M.~A. Torres~Arango, and J.~Simonelli, ``5 principles for 800 {VDC}
  in {AI} data centers: Rack-level architectures as the immediate enabler,''
  Schneider Electric, White Paper 213, Mar. 2026.

\bibitem{mughees2025short}
M.~Mughees, Y.~Li, Y.~Chen, and Y.~R. Li, ``Short-term load forecasting for
  {AI}-data center,'' in \emph{IEEE Power \& Energy Society General Meeting},
  2025, pp. 1--5.

\bibitem{chen2026gmpc}
X.~Chen, ``Grid-mode-aware model predictive control of hybrid energy storage
  systems for {AI} data center power smoothing,'' 2026, arXiv:2609.04398.

\bibitem{mandi2024dfl}
J.~Mandi \emph{et~al.}, ``Decision-focused learning: Foundations, state of the
  art, benchmark and future opportunities,'' \emph{Journal of Artificial
  Intelligence Research}, vol.~80, pp. 1623--1701, 2024.

\bibitem{depoortere2026decision}
J.~Depoortere, H.~Kazmi, and J.~Driesen, ``Decision-focused learning for
  optimal {PV}-battery scheduling,'' \emph{Journal of Energy Storage}, vol.
  154, 2026, {Art.~no.}~121152.

\bibitem{yan2026predict}
S.~Yan, J.~Zhang, X.~Yao, J.~Huang, and Y.~Shi, ``A predict-then-schedule
  framework for power distribution networks with {AI} data centers,'' 2026,
  arXiv:2607.17514.

\bibitem{cheng2021data}
J.~Cheng, M.~Pavone, S.~Katti, S.~Chinchali, and A.~Tang, ``Data sharing and
  compression for cooperative networked control,'' in \emph{Advances in Neural
  Information Processing Systems}, vol.~34, 2021, pp. 5947--5958.

\bibitem{persak2025forecast}
E.~Per{\v{s}}ak and M.~F. Anjos, ``Decision-focused forecasting: A
  differentiable multistage optimisation architecture,'' 2025,
  arXiv:2405.14719v2.

\bibitem{zuliani2025bpmpc}
R.~Zuliani, E.~C. Balta, and J.~Lygeros, ``{BP-MPC}: Optimizing the closed-loop
  performance of {MPC} using backpropagation,'' \emph{IEEE Transactions on
  Automatic Control}, vol.~70, no.~9, pp. 5690--5704, 2025.

\bibitem{rawlings2017model}
J.~B. Rawlings, D.~Q. Mayne, and M.~M. Diehl, \emph{Model Predictive Control:
  Theory, Computation, and Design}, 2nd~ed.\hskip 1em plus 0.5em minus
  0.4em\relax Madison, WI, USA: Nob Hill Publishing, 2017.

\bibitem{pozo2023convex}
D.~Pozo, ``Convex hull formulations for linear modeling of energy storage
  systems,'' \emph{IEEE Transactions on Power Systems}, vol.~38, no.~6, pp.
  5934--5936, Nov. 2023.

\bibitem{nazir2023dispatch}
N.~Nazir and M.~Almassalkhi, ``Guaranteeing a physically realizable battery
  dispatch without charge-discharge complementarity constraints,'' \emph{IEEE
  Transactions on Smart Grid}, vol.~14, no.~3, pp. 2473--2476, 2023.

\bibitem{kull2021field}
T.~Kull, B.~Zeilmann, and G.~Fischerauer, ``Field-ready implementation of
  linear economic model predictive control for microgrid dispatch in small and
  medium enterprises,'' \emph{Energies}, vol.~14, no.~13, 2021,
  {Art.~no.}~3921.

\bibitem{bolte2021conservative}
J.~Bolte and E.~Pauwels, ``Conservative set valued fields, automatic
  differentiation, stochastic gradient methods and deep learning,''
  \emph{Mathematical Programming}, vol. 188, pp. 19--51, 2021.

\bibitem{rockafellar1998variational}
R.~T. Rockafellar and R.~J.-B. Wets, \emph{Variational Analysis}, ser.
  Grundlehren der mathematischen Wissenschaften.\hskip 1em plus 0.5em minus
  0.4em\relax Berlin, Germany: Springer, 1998, vol. 317.

\bibitem{bolte2022automatic}
J.~Bolte, E.~Pauwels, and S.~Vaiter, ``Automatic differentiation of nonsmooth
  iterative algorithms,'' in \emph{Advances in Neural Information Processing
  Systems}, vol.~35, 2022, pp. 26\,404--26\,417.

\bibitem{samsi2021supercloud}
S.~Samsi \emph{et~al.}, ``The {MIT} {Supercloud} dataset,'' in \emph{IEEE High
  Performance Extreme Computing Conference}, 2021, pp. 1--8.

\end{thebibliography}
\end{document}